\documentclass[11pt,a4paper]{amsart}
\usepackage[T1]{fontenc}
\usepackage{lmodern}
\usepackage[hmargin=2.5cm,vmargin=2.3cm]{geometry}
\usepackage{amsmath,amssymb,amsthm,mathtools}
\usepackage{graphicx}
\usepackage{booktabs}
\usepackage{array}
\usepackage{xcolor}
\usepackage[colorlinks=true,linkcolor=blue,citecolor=blue,urlcolor=blue]{hyperref}

\newif\ifshowedits \showeditsfalse
\ifshowedits
  \newcommand{\red}[1]{\textcolor{red}{#1}}
\else
  \newcommand{\red}[1]{#1}
\fi

\newcommand{\gap}{\par\vspace{2mm}}
\newcommand{\itemgap}{\setlength{\itemsep}{2mm}}

\newtheorem{theorem}{Theorem}[section]
\newtheorem{lemma}[theorem]{Lemma}
\newtheorem{proposition}[theorem]{Proposition}
\newtheorem{corollary}[theorem]{Corollary}
\newtheorem{question}[theorem]{Question}
\theoremstyle{remark}
\newtheorem{remark}{Remark}[section]
\numberwithin{equation}{section}
\makeatletter\def\@captionfont{\normalfont\small}\makeatother

\newcommand{\C}{\mathbb{C}}
\newcommand{\R}{\mathbb{R}}
\newcommand{\Z}{\mathbb{Z}}
\newcommand{\D}{\mathbb{D}}
\newcommand{\T}{\mathcal{T}}
\newcommand{\re}{\operatorname{Re}}
\newcommand{\im}{\operatorname{Im}}
\newcommand{\Fix}{\operatorname{Fix}}
\newcommand{\Log}{\operatorname{Log}}
\newcommand{\Arg}{\operatorname{Arg}}
\newcommand{\apd}{\alpha_{\mathrm{pd}}}
\newcommand{\av}{\alpha_{\mathrm{v}}}

\begin{document}

\title[The Tandelbrot set: Jordan boundaries, cusps and real dynamics]{The Tandelbrot set: Jordan boundaries, cusps and real dynamics}

\author{Molla Basir Ahamed}
\address{Molla Basir Ahamed, Department of Mathematics, Jadavpur
University, Kolkata, West Bengal 700032, \mbox{India}}
\email{mbahamed.math@jadavpuruniversity.in}

\author{Sayantan Chakraborty}
\address{Sayantan Chakraborty, Department of Mathematics, Jadavpur
University, Kolkata, West Bengal 700032, \mbox{India}}
\email{chakrabortysayantan51@gmail.com}

\author{Subarna Ghosh}
\address{Subarna Ghosh, Department of Mathematics, Jadavpur
University, Kolkata, West Bengal 700032, \mbox{India}}
\email{subarnaghosh950@gmail.com}


\begin{abstract}
The Tandelbrot set, introduced by Astorg, Benini and Fagella,
provides a parameter-space model for the bifurcations of
asymptotic values of transcendental meromorphic maps.
We investigate the geometry of its main shell component and
the dynamics of its real slice by allowing the multiplier
$\rho$ of the distinguished attracting fixed point to vary
in the punctured unit disc.
We construct an explicit uniformisation of the nonzero
fixed-point locus, in which the multiplier takes the form
\[
\frac{1}{\rho} \left(\frac{\xi}{\sinh \xi}\right)^2.
\]
This representation yields a conformal parametrisation of
the main shell component and a description of its boundary.
We prove that the boundary is a Jordan curve with infinitely
many cusps accumulating at the virtual centre.
A key ingredient is a rigidity theorem asserting that each
map in the family has at most one non-repelling fixed point
distinct from the distinguished attracting fixed point.
For real multipliers, we obtain a complete classification
of the real parameter slice. Positive multipliers give rise
to a single fixed-point component terminating at a parabolic
cusp, whereas negative multipliers produce exactly one
period-doubling bifurcation followed by a period-two
component terminating at a virtual centre.
We also determine the period-two virtual cycle parameters
explicitly in terms of the Lambert $W$-function.
\end{abstract}
\maketitle
\section{Introduction and main contributions}

\subsection{From the Mandelbrot set to the Tandelbrot set}
The geometry of parameter spaces is a central theme in
complex dynamics. A fundamental example is provided by the
quadratic family
\[
f_c(z)=z^2+c,\qquad c\in\mathbb C,
\]
whose connectedness locus, the Mandelbrot set $\mathcal M$,
encodes the bifurcations of its unique finite critical point.
Among the most accessible features of $\mathcal M$ are
its main hyperbolic component and its real slice.
The former admits the classical multiplier parametrisation
\[
c=\frac{\mu}{2}-\frac{\mu^2}{4},
\qquad |\mu|<1,
\]
while the latter is the interval
$\mathcal M\cap\mathbb R=[-2,1/4]$.
These descriptions illustrate how the geometry of a
parameter space can be recovered from the dynamics of
its distinguished singular orbit.

For transcendental meromorphic maps, asymptotic values
provide an additional mechanism for bifurcation.
Their presence introduces phenomena with no direct
counterpart in the quadratic family, including virtual
cycles and virtual centres of parameter components.
It is therefore natural to investigate how far the
classical description of the main hyperbolic component
of the Mandelbrot set extends to parameter spaces
governed by asymptotic values. \gap

In \cite{ABF}, Astorg~et~al.\ introduced the family $T_\alpha=T_{\alpha,1/8}$, where for $\rho\in\C^*:=\C\setminus\{0\}$ and $\alpha\in\C\setminus\{1\}$
\begin{equation}\label{eq:family}
T_{\alpha,\rho}(z)=\frac{e^{\rho(\alpha-1)z}-1}{\alpha e^{\rho(\alpha-1)z}-1}.
\end{equation}
For $\alpha\neq0$, these are meromorphic maps without critical points, with two asymptotic values $1$ and $1/\alpha$, and with a fixed point at $0$ of multiplier $\rho$; the choice $\rho=1/8$ is a matter of convenience~\mbox{\cite[Remark~4.2]{ABF}}. For $\rho=1/8$ and $|\alpha|<1$, the value $1$ is always attracted to $0$, while $1/\alpha$ is free, and the \emph{Tandelbrot set}
\[
\T=\mathopen{\red{\bigg\{}}\alpha:\ T_\alpha^n\red{\bigg(\frac{1}{\alpha}\bigg)}\not\to0\ \text{ as }\ n\to\infty\mathclose{\red{\bigg\}}}
\]
is the analogue of the Mandelbrot set. It is shown in \cite{ABF} that $\T$ is a full, connected compact subset of the unit disc~(connectedness and fullness were first proved in \cite{CJK23}) whose boundary is the bifurcation locus of the family (in the sense of \cite{ABF21}), that every tangent-like map is hybrid equivalent to some $T_\alpha$, and that homeomorphic copies of $\partial\T$ appear in the bifurcation loci of quite general families of meromorphic maps. Earlier work on $\T$, on its hyperbolic components and on closely related parameter planes is contained in \cite{CJK22,CJK23,Ga11,GK08,Yu12}.\gap
The significance of the Tandelbrot set extends beyond
the particular family in which it is defined.

The universality results of Astorg, Benini and Fagella
show that its boundary occurs, up to homeomorphism,
in the bifurcation loci of broad classes of meromorphic
families. Consequently, a detailed understanding of its
geometry provides a natural setting in which to examine
the parameter-space phenomena associated with
asymptotic values.

Several fundamental topological and dynamical properties
of this parameter space are already available.
Its finer geometry, however, leads to further questions
concerning the global structure of the main shell
component, the distribution of its parabolic parameters,
and the bifurcations encountered along the real axis.
These questions form the principal motivation for the
present work.

\subsection{The geometric problem}
Up to affine conjugacy the maps \eqref{eq:family} with $\alpha\neq0$ are all the transcendental meromorphic maps with exactly two singular values, both of them finite asymptotic values, having a fixed point of multiplier $\rho$ (see \cite[Section~7]{FK21} and \cite[Lemma~4.3]{ABF}, whose proof applies to any multiplier); when $\rho$ lies in the punctured unit disc $\D^*$ this is the slice of parameter space studied by Chen~et~al.~\cite{CJK23}, see Remark~\ref{rem:CJK}. For $\rho\in\D^*$, we put
\[
\T_\rho=\mathopen{\red{\bigg\{}}\alpha\in\C\setminus\{0,1\}:\ T_{\alpha,\rho}^n\red{\bigg(\frac{1}{\alpha}\bigg)}\not\to0\ \text{ as }\ n\to\infty\mathclose{\red{\bigg\}}},
\]
so that parameters for which the orbit of $1/\alpha$ ends at a pole belong to $\T_\rho$, and we let $S_1(\rho)$ be the set of all $\alpha\in\C\setminus\{0,1\}$ for which $T_{\alpha,\rho}$ has an attracting fixed point $p\neq 0$ whose basin contains $1/\alpha$. Thus $S_1(\rho)\subset\T_\rho$; in the terminology of Fagella and Keen \cite{FK21}, $S_1(\rho)$ is the union of the \emph{shell components} of period one for the free asymptotic value $1/\alpha$. For $\rho=1/8$ it is the \emph{main component} $S_1$ of $\T$ of \cite{ABF} (Remark~\ref{rem:ABF}), and we call $S_1(\rho)$ the \emph{main shell component}. The preceding discussion leads to the following questions.
\begin{question}\label{Q1}
Does the main shell component $S_1(\rho)$ admit an
explicit conformal parametrisation in terms of the
multiplier of its attracting fixed point?
Can this parametrisation be extended to describe
its boundary and its parabolic parameters?
\end{question}
\begin{question}\label{Q2}
Is $\partial S_1(\rho)$ a Jordan curve for every $\rho\in\mathbb D^*$?
In particular, can distinct boundary parameters in
the uniformising coordinate give rise to the same
map in the family?
\end{question}
\begin{question}\label{Q3}
For real $\rho\in(-1,1)\setminus\{0\}$, what is the
precise structure of $\mathcal T_\rho\cap\mathbb R$?
How does the sign of $\rho$ influence the occurrence
of period-doubling bifurcations?
\end{question}

We give complete answers to these questions.
The first two are addressed through an explicit
uniformisation of the fixed-point locus and a rigidity
result for non-repelling fixed points.
The third is resolved by combining this uniformisation
with the order properties of real orbits and the
negative Schwarzian derivative of the corresponding
real maps.

The general theory of shell components developed by
Fagella and Keen~\cite{FK21} establishes the universal
covering property of the multiplier map and the local
connectivity of the boundaries under suitable hypotheses.
For the family considered here, Chen, Jiang and
Keen~\cite{CJK23} obtained further structural properties,
including simple connectivity and piecewise analyticity
of the boundaries. The uniqueness of the period-one
component is also known from the work of
Ga{\l}\k{a}zka~\cite{Ga11} and Chen, Jiang and
Keen~\cite{CJK23}.

These results provide the starting point for our
investigation. In particular, local connectivity alone
does not exclude self-intersections of a boundary
parametrisation, and the universal covering property
of the multiplier map does not directly determine
the location or distribution of the cusps.

Our approach is inspired by the fixed-point
parametrisation employed by Keen and Kotus~\cite{KK97}
for the tangent family and subsequently developed
in related settings by Chen and Keen~\cite{CK24}.
For the present family, this approach leads to an
explicit representation of the parameter and the
multiplier in a common coordinate.
The resulting identities allow us to establish global
boundary injectivity and to determine the real
bifurcation structure for the full range of real
attracting multipliers.\gap
\medskip
\noindent
\textbf{A rigidity phenomenon for non-repelling fixed points.}
One of the principal difficulties in describing the
boundary of the main shell component is to exclude
self-intersections of its natural parametrisation.
In the present setting, this geometric problem can be
reduced to a dynamical question concerning the
coexistence of non-repelling fixed points.

We prove that, for every $\rho\in\mathbb D^*$,
the map $T_{\alpha,\rho}$ admits at most one
non-repelling fixed point distinct from the attracting
fixed point at the origin.
The result includes irrationally indifferent fixed
points, for which the usual argument based on the
allocation of singular values to attracting and
parabolic basins is insufficient.

This rigidity property yields the injectivity of
the boundary parametrisation and consequently the
Jordan curve property of $\partial S_1(\rho)$.

The proof relies on a relation between the multipliers
of two distinct fixed points $u$ and $v$,
\[
T_{\alpha,\rho}'(u)T_{\alpha,\rho}'(v)
=
\sigma^2\left(
\frac{\rho(\alpha-1)(u-v)}{2}
\right),
\qquad
\sigma(\xi)=\frac{\xi}{\sinh\xi}.
\]
This identity permits a local holomorphic deformation
of a hypothetical pair of non-repelling fixed points
in the two-parameter family.
The deformation decreases the moduli of both multipliers while preserving the attracting character
of the fixed point at the origin.
The resulting configuration would require three
distinct attracting fixed points, contradicting
the available singular-value bound.

\subsection{Main contributions}
The principal results of this paper fall into three
closely related groups.

\medskip
\noindent
\textbf{I. Uniformisation and boundary geometry.}
We construct an explicit parametrisation of the
nonzero fixed-point locus of the family
$T_{\alpha,\rho}$.
For $\rho\in\mathbb D^*$, this parametrisation
determines a conformal map onto the main shell
component and gives a complete description of its
boundary. In particular, we determine all parameters
corresponding to prescribed indifferent multipliers
and obtain their asymptotic distribution near the
virtual centre.

\medskip
\noindent
\textbf{II. Fixed-point rigidity and Jordan boundaries.}
We establish a bound on the number of non-repelling
fixed points of $T_{\alpha,\rho}$.
As a consequence, the boundary of the main shell
component is a Jordan curve with infinitely many
cusps accumulating at the virtual centre.

\medskip
\noindent
\textbf{III. Classification of the real slices.}
We determine the real parameter slice for every
real attracting multiplier.
For positive multipliers, the real slice terminates
at a parabolic cusp and contains no period-doubling
bifurcation. For negative multipliers, precisely one
period-doubling bifurcation occurs, followed by a
period-two component terminating at a virtual centre.

We further obtain explicit expressions for the
period-two virtual cycle parameters and an improved
enclosure for the Tandelbrot set.

Table~\ref{tab:comparison} summarises some of the
principal similarities and differences between the
quadratic family and the family considered here.
The comparison highlights the influence of replacing
a free critical value by a free asymptotic value,
particularly in the geometry of the main component
and the bifurcation structure of the real slice.

\begin{table}[ht]
\centering
\small
\renewcommand{\arraystretch}{1.25}
\begin{tabular}{>{\raggedright\arraybackslash}p{0.27\textwidth}
                >{\raggedright\arraybackslash}p{0.27\textwidth}
                >{\raggedright\arraybackslash}p{0.36\textwidth}}
\toprule
\textbf{Property} & \textbf{Quadratic family} & \textbf{Tandelbrot family} \\
\midrule
Distinguished free singular value & Critical value & Asymptotic value \\
Main component & Main cardioid & Main shell component \\
Multiplier map & Conformal onto $\D$ & Universal covering of $\D^*$ \\
Centre & Superattracting parameter & Virtual centre \\
Main boundary & Jordan curve & Jordan curve \\
Number of main boundary cusps & One & Infinitely many \\
Real period doubling & Infinite cascade & None for $\rho>0$, exactly one for $\rho<0$ along the classified free orbit \\
\bottomrule
\end{tabular}
\vspace{\abovecaptionskip}
\caption{The quadratic family and the Tandelbrot family.}
\label{tab:comparison}
\end{table}
\newpage

\subsection{Methods and organisation of the paper}
The paper is organised as follows.
In Section~2, we establish the basic properties of
the family and construct an explicit parametrisation
of its nonzero fixed-point locus.
Section~3 is devoted to the conformal uniformisation
of the main shell component.
In Section~4, we study the boundary parametrisation,
establish the rigidity theorem for non-repelling
fixed points, and prove the Jordan curve property.
Sections~5 and~6 provide the classification of the
real slices for positive and negative multipliers,
respectively.
In Section~7, we determine the period-two virtual
cycle parameters and obtain an improved enclosure
for the Tandelbrot set.
We conclude with several questions concerning
higher-period components and the geometry near
the virtual centre.

\section{The family and its fixed-point locus}\label{sec:family}

Throughout the paper, $\rho\in\C^*$ is fixed, $T_\alpha=T_{\alpha,\rho}$ is the map \eqref{eq:family}, $\D$ is the unit disc and $\D^*=\D\setminus\{0\}$.

\begin{lemma}\label{lem:basic}
Let $\alpha\in\C\setminus\{1\}$ and write $w=e^{\rho(\alpha-1)z}$.
\begin{enumerate}\itemgap
\item[(a)] $T_\alpha=M_\alpha\circ\exp(\rho(\alpha-1)\,\cdot\,)$, where $M_\alpha(w)=(w-1)/(\alpha w-1)$ is a M\"obius transformation. If $\alpha\neq0$, then $T_\alpha$ is a transcendental meromorphic function without critical points, it omits the values $1=M_\alpha(0)$ and $1/\alpha=M_\alpha(\infty)$, and these are its asymptotic values and its only singular values. The map $T_0(z)=1-e^{-\rho z}$ is entire and $1$ is its only finite singular value.
\item[(b)] $T_\alpha(0)=0$ and
\begin{equation}\label{eq:derivative}
T_\alpha'(z)=\frac{\rho(\alpha-1)^2\,w}{(\alpha w-1)^2};\qquad\text{in particular } T_\alpha'(0)=\rho.
\end{equation}
\item[(c)] If $\alpha\neq 0$, then $T_{1/\alpha}(\alpha z)=\alpha\,T_\alpha(z)$ for all $z$. Thus $z\mapsto\alpha z$ conjugates $T_\alpha$ to $T_{1/\alpha}$; it fixes $0$ and maps the asymptotic values $1/\alpha$ and $1$ of $T_\alpha$ to the asymptotic values $1$ and $\alpha$ of $T_{1/\alpha}$, respectively.
\end{enumerate}
\end{lemma}

\begin{proof}
(a) By \eqref{eq:family}, $T_\alpha(z)=M_\alpha(w)$ with $w=e^{\rho(\alpha-1)z}$. Since $\alpha\neq1$, the map $M_\alpha$ is a M\"obius transformation, and hence a homeomorphism of the Riemann sphere $\widehat{\C}=\C\cup\{\infty\}$ onto itself. With the convention $1/0=\infty$, we have
\[
M_\alpha(0)=1,\qquad M_\alpha(\infty)=\frac1\alpha,\qquad M_\alpha\Bigl(\frac1\alpha\Bigr)=\infty,\qquad M_\alpha'(w)=\frac{\alpha-1}{(\alpha w-1)^2}.
\]
Let $\alpha\neq0$. The map $z\mapsto e^{\rho(\alpha-1)z}$ is a covering map of $\C$ onto $\C^*$, and $M_\alpha$ maps $\C^*$ homeomorphically onto $\widehat{\C}\setminus\{1,1/\alpha\}$. Hence the meromorphic function $T_\alpha$ is a covering map of $\C$ onto $\widehat{\C}\setminus\{1,1/\alpha\}$. Consequently, $T_\alpha$ has no critical points, it omits the values $1$ and $1/\alpha$, and it has no singular values other than these two. It is transcendental, because it has infinitely many poles, namely the solutions of $e^{\rho(\alpha-1)z}=1/\alpha$. Moreover, $w\to0$ as $z\to\infty$ along the ray on which $\rho(\alpha-1)z$ is negative, and $w\to\infty$ along the opposite ray; along these rays $T_\alpha(z)$ tends to $M_\alpha(0)=1$ and to $M_\alpha(\infty)=1/\alpha$, respectively, so that both values are asymptotic values. For $\alpha=0$ we have $M_0(w)=1-w$, so that $T_0(z)=1-e^{-\rho z}$ is an entire function and a covering map of $\C$ onto $\C\setminus\{1\}$, with the asymptotic value $1$; hence $1$ is its only finite singular value.\gap

(b) We have $T_\alpha(0)=M_\alpha(1)=0$, and by the chain rule $T_\alpha'(z)=M_\alpha'(w)\,\rho(\alpha-1)\,w$, which is \eqref{eq:derivative}. For $z=0$ we get $w=1$ and $T_\alpha'(0)=\rho$.\gap

(c) Let $\alpha\neq0$; as $\alpha\neq1$, the map $T_{1/\alpha}$ is defined. Since $\rho(1/\alpha-1)\alpha z=-\rho(\alpha-1)z$, the exponential occurring in $T_{1/\alpha}(\alpha z)$ is $w^{-1}$, and therefore
\[
T_{1/\alpha}(\alpha z)=\frac{w^{-1}-1}{\alpha^{-1}w^{-1}-1}=\frac{\alpha(1-w)}{1-\alpha w}=\alpha\,T_\alpha(z).
\]
Thus $z\mapsto\alpha z$ conjugates $T_\alpha$ to $T_{1/\alpha}$. This map fixes $0$, and it sends $1/\alpha$ to $1$ and $1$ to $\alpha$, which by (a) are the asymptotic values of $T_{1/\alpha}$.
\end{proof}

We shall use the following classical fact \cite[Theorem~7]{Ber93}: \emph{every cycle of immediate attracting basins or of Leau domains (immediate parabolic basins) of a meromorphic function contains a singular value of the function.}

\begin{lemma}[Singular values and attracting basins]\label{lem:cycles}

Let $\rho\in\D^*$.
\begin{enumerate}\itemgap
\item[(a)] The map $T_0$ has no attracting or parabolic cycle other than the fixed point $0$.
\item[(b)] Let $\alpha\in\C\setminus\{0,1\}$. Then $T_\alpha$ has at most one cycle other than $0$ which is attracting or parabolic. If $p\neq0$ is an attracting fixed point of $T_\alpha$, then one of the asymptotic values $1,1/\alpha$ lies in the immediate basin of $0$ and the other one in the immediate basin of $p$.
\item[(c)] Let $\alpha\in\C\setminus\{0,1\}$. If each of the asymptotic values $1$ and $1/\alpha$ is either attracted to $0$ or a pole of $T_\alpha$, then $T_\alpha$ has no attracting or parabolic cycle other than $0$.
\end{enumerate}
\end{lemma}

\begin{proof}
By Lemma~\ref{lem:basic}(b), $T_\alpha'(0)=\rho$, and $|\rho|<1$; hence $0$ is an attracting fixed point of $T_\alpha$ for every $\alpha\in\C\setminus\{1\}$. Let $C$ be an attracting or parabolic cycle of $T_\alpha$. By the fact quoted above, the cycle of immediate basins (respectively, of Leau domains) of $C$ contains a singular value $v$ of $T_\alpha$. Such a point $v$ belongs to the Fatou set of $T_\alpha$. Hence $v$ is finite and all its iterates $T_\alpha^n(v)$ are defined, so that in particular $v$ is not a pole, and $T_\alpha^n(v)$ converges to the cycle $C$ as $n\to\infty$. Since the orbit of a point cannot converge to two different cycles, distinct attracting or parabolic cycles capture distinct singular values in this way.\gap

(a) By Lemma~\ref{lem:basic}(a), the only finite singular value of $T_0$ is $1$. It is captured by the attracting fixed point $0$, so that $T_0$ has no other attracting or parabolic cycle.\gap

(b) By Lemma~\ref{lem:basic}(a), the singular values of $T_\alpha$ are $1$ and $1/\alpha$. One of them is captured by the attracting fixed point $0$, so that at most one further attracting or parabolic cycle exists. If $p\neq0$ is an attracting fixed point, then each of the immediate basins of $0$ and of $p$ contains a singular value, and these two values are distinct; this is the second assertion.\gap

(c) Suppose that $T_\alpha$ has an attracting or parabolic cycle $C$ other than $0$. By the first part of the proof, one of the values $1$ and $1/\alpha$ is not a pole, and its orbit converges to $C$; in particular, this value is not attracted to $0$. This contradicts the hypothesis.
\end{proof}

\begin{lemma}\label{lem:stability}
Let $\alpha_0\in\C\setminus\{1\}$, let $p_0$ be an attracting fixed point of $T_{\alpha_0}$ and let $v_0\in\C$ be a point of its basin. Let $p$ and $v$ be continuous functions defined near $\alpha_0$ with $p(\alpha_0)=p_0$, $v(\alpha_0)=v_0$ and $T_\alpha(p(\alpha))=p(\alpha)$. Then $v(\alpha)$ lies in the basin of the attracting fixed point $p(\alpha)$ of $T_\alpha$ for all $\alpha$ sufficiently close to $\alpha_0$.
\end{lemma}

\begin{proof}
Since $p_0$ is an attracting fixed point of $T_{\alpha_0}$, it is not a pole, and $|T_{\alpha_0}'(p_0)|<1$. Hence we can choose $r>0$ and $c<1$ such that $T_{\alpha_0}$ has no pole in the closed disc $\overline{D}(p_0,2r)$ and $|T_{\alpha_0}'|\le c$ there. By \eqref{eq:family}, the set $\mathcal{U}$ of all $(\alpha,z)\in(\C\setminus\{1\})\times\C$ such that $z$ is not a pole of $T_\alpha$, that is, such that $\alpha e^{\rho(\alpha-1)z}\neq1$, is open in $\C^2$, and the maps $(\alpha,z)\mapsto T_\alpha(z)$ and $(\alpha,z)\mapsto T_\alpha'(z)$ are continuous on $\mathcal{U}$. Since $\overline{D}(p_0,2r)$ is compact and $p$ is continuous, there is $\delta>0$ such that, for $|\alpha-\alpha_0|<\delta$, the map $T_\alpha$ has no pole in $\overline{D}(p_0,2r)$,
\[
|T_\alpha'|\le c':=\frac{1+c}{2}<1\quad\text{on }D(p_0,2r),\qquad\text{and}\qquad|p(\alpha)-p_0|<\frac r4.
\]
Fix such an $\alpha$. Then $D(p(\alpha),r)\subset D(p_0,2r)$, and integrating $T_\alpha'$ along the segment from $p(\alpha)$ to $z$ we obtain
\[
|T_\alpha(z)-p(\alpha)|=|T_\alpha(z)-T_\alpha(p(\alpha))|\le c'\,|z-p(\alpha)|\qquad\text{for }z\in D(p(\alpha),r).
\]
Thus $p(\alpha)$ is an attracting fixed point of $T_\alpha$, the map $T_\alpha$ maps $D(p(\alpha),r)$ into itself, and $T_\alpha^k(z)\to p(\alpha)$ as $k\to\infty$ for every $z\in D(p(\alpha),r)$; that is, $D(p(\alpha),r)$ is contained in the basin of $p(\alpha)$.\gap

Since $v_0$ lies in the basin of $p_0$, there is $n\ge0$ such that $T_{\alpha_0}^n(v_0)\in D(p_0,r/4)$. The points $v_0,\dots,T^{n-1}_{\alpha_0}(v_0)$ are not poles of $T_{\alpha_0}$, so $(\alpha,z)\mapsto T_\alpha^n(z)$ is continuous near $(\alpha_0,v_0)$. As $v$ is continuous and $v(\alpha_0)=v_0$, we conclude that
\[
T_\alpha^n(v(\alpha))\in D(p_0,r/2)\subset D(p(\alpha),r)
\]
for $\alpha$ close to $\alpha_0$, where the inclusion holds because $|p(\alpha)-p_0|<r/4$. By the first part of the proof, the orbit of $v(\alpha)$ under $T_\alpha$ then converges to $p(\alpha)$.
\end{proof}

The fixed-point equation
\[
u=\frac{e^{\rho(\alpha-1)u}-1}
{\alpha e^{\rho(\alpha-1)u}-1}
\]
contains the parameter $\alpha$ both algebraically
and through the exponential term.
A natural way to separate these two occurrences is
to introduce the coordinate
\[
\xi=\frac{\rho(\alpha-1)u}{2}.
\]
In this coordinate, the fixed-point equation reduces
to an algebraic relation in $\alpha$ and $u$,
and the multiplier admits a particularly simple
representation in terms of the even meromorphic
function $\sigma(\xi)=\xi/\sinh\xi$.
This observation is the starting point of our analysis.

Let $\sigma(\xi)=\xi/\sinh\xi$, an even meromorphic function with $\sigma(0)=1$, without zeros and with simple poles at the points of $\pi i\Z\setminus\{0\}$. We define
\begin{equation}\label{eq:Au}
A_\rho(\xi)=\frac{\rho-\sigma(\xi)e^{-\xi}}{\rho-\sigma(\xi)e^{\xi}},\qquad u_\rho(\xi)=1-\frac{\sigma(\xi)e^{\xi}}{\rho},\qquad m_\rho(\xi)=\frac{\sigma(\xi)^2}{\rho},
\end{equation}
and let
\begin{gather*}
E_\rho=\{\xi\in\C\setminus\pi i\Z:\ \sigma(\xi)e^{\xi}\neq\rho\},\\
\Fix_\rho=\{(\alpha,u)\in(\C\setminus\{1\})\times\C^*:\ T_{\alpha,\rho}(u)=u\}.
\end{gather*}

In addition to \eqref{eq:Au}, we use the meromorphic functions
\begin{equation}\label{eq:ab}
a(\xi)=\frac{\sigma(\xi)e^{-\xi}}{\rho}=\frac{2\xi}{\rho\,(e^{2\xi}-1)},\qquad b(\xi)=\frac{\sigma(\xi)e^{\xi}}{\rho}=\frac{2\xi}{\rho\,(1-e^{-2\xi})},
\end{equation}
so that
\begin{equation}\label{eq:abrelations}
A_\rho=\frac{1-a}{1-b},\qquad u_\rho=1-b,\qquad m_\rho=\rho\,ab,\qquad b=e^{2\xi}a,\qquad b(\xi)-a(\xi)=\frac{2\xi}{\rho},
\end{equation}
and $E_\rho=\{\xi\in\C\setminus\pi i\Z:\ b(\xi)\neq1\}$. Since $\sigma$ is even, $a(-\xi)=b(\xi)$.

\begin{theorem}\label{thm:A}
Let $\rho\in\C^*$. Then $\xi\mapsto(A_\rho(\xi),u_\rho(\xi))$ is a bijection of $E_\rho$ onto $\Fix_\rho$, and its inverse is the map $(\alpha,u)\mapsto\rho(\alpha-1)u/2$. The multiplier of the fixed point $u_\rho(\xi)$ of $T_{A_\rho(\xi),\rho}$ is $m_\rho(\xi)$. Moreover, if $\xi$ and $-\xi$ both belong to $E_\rho$, then $A_\rho(-\xi)=1/A_\rho(\xi)$ and $u_\rho(-\xi)=A_\rho(\xi)\,u_\rho(\xi)$.
\end{theorem}

\begin{proof}[Proof of Theorem~\ref{thm:A}]
Let $(\alpha,u)\in\Fix_\rho$ and put
\[
\xi=\tfrac12\rho(\alpha-1)u,\qquad w=e^{2\xi}=e^{\rho(\alpha-1)u},\qquad a_0=1-\alpha u,\qquad b_0=1-u .
\]
Then $b_0-a_0=(\alpha-1)u=2\xi/\rho$. The equation $T_\alpha(u)=u$ means that $\alpha w\neq1$ and $w-1=u(\alpha w-1)$, that is, $w\,a_0=b_0$. If $a_0=0$, then $b_0=0$, so $u=1$ and $\alpha=1$, which is excluded. Hence $a_0\neq0$ and $e^{2\xi}=b_0/a_0$. If $\xi\in\pi i\Z$, then $b_0=a_0$, so $\xi=0$ and $(\alpha-1)u=0$, which is impossible. Therefore $\xi\notin\pi i\Z$, and from $a_0(e^{2\xi}-1)=b_0-a_0=2\xi/\rho$ we obtain $a_0=a(\xi)$ and $b_0=e^{2\xi}a_0=b(\xi)$. As $u\neq0$ we have $b(\xi)\neq1$, so $\xi\in E_\rho$; moreover $u=1-b(\xi)=u_\rho(\xi)$ and $\alpha=(1-a_0)/u=A_\rho(\xi)$.\gap

Conversely, let $\xi\in E_\rho$ and put $a=a(\xi)$, $b=b(\xi)$, $u=1-b$ and $\alpha=(1-a)/(1-b)$. These numbers are finite, $a\neq0$ because $\sigma$ has no zeros, $u\neq0$ because $b\neq1$, and $b\neq a$ because $e^{2\xi}\neq1$; hence $\alpha\neq1$. We have $1-\alpha u=a$ and $\rho(\alpha-1)u=\rho(b-a)=2\xi$, so that $w:=e^{\rho(\alpha-1)u}=e^{2\xi}=b/a$. Furthermore
\[
\alpha w-1=\frac{\alpha b-a}{a},\qquad \alpha b-a=\frac{(1-a)b-a(1-b)}{1-b}=\frac{b-a}{1-b}\neq0,
\]
and therefore
\[
T_\alpha(u)=\frac{w-1}{\alpha w-1}=\frac{b-a}{\alpha b-a}=1-b=u.
\]
Thus $(\alpha,u)\in\Fix_\rho$, and $\rho(\alpha-1)u/2=\xi$. This proves that the two maps in the statement are mutually inverse bijections.\gap

For the multiplier we insert $\alpha-1=(b-a)/(1-b)$, $w=b/a$ and $\alpha w-1=(b-a)/(a(1-b))$ into \eqref{eq:derivative}:
\[
T_\alpha'(u)=\rho\,\frac{(b-a)^2}{(1-b)^2}\cdot\frac ba\cdot\frac{a^2(1-b)^2}{(b-a)^2}=\rho\,ab=\frac{\sigma(\xi)^2}{\rho}.
\]
Finally, if $\xi,-\xi\in E_\rho$, then $a(-\xi)=b(\xi)$ and $b(-\xi)=a(\xi)$ give
\[
A_\rho(-\xi)=\frac{1-b(\xi)}{1-a(\xi)}=\frac{1}{A_\rho(\xi)}\qquad\text{and}\qquad u_\rho(-\xi)=1-a(\xi)=A_\rho(\xi)\,u_\rho(\xi).\qedhere
\]
\end{proof}

In particular, a nonzero fixed point $u$ of $T_{\alpha,\rho}$ has multiplier $\rho(1-u)(1-\alpha u)$ (Lemma~\ref{cor:multiplier}(a)).

\begin{lemma}\label{cor:multiplier}
Let $\rho\in\C^*$.
\begin{enumerate}\itemgap
\item[(a)] If $u\neq0$ is a fixed point of $T_{\alpha,\rho}$, $\alpha\in\C\setminus\{1\}$, then $T_{\alpha,\rho}'(u)=\rho\,(1-u)(1-\alpha u)$.
\item[(b)] For $\tau\in\C^*$, the set of parameters $\alpha\in\C\setminus\{1\}$ for which $T_{\alpha,\rho}$ has a nonzero fixed point of multiplier $\tau$ is $\{A_\rho(\xi):\ \xi\in E_\rho,\ \sigma(\xi)^2=\rho\tau\}$.
\item[(c)] On $E_\rho$,
\begin{equation}\label{eq:Aprime}
A_\rho'(\xi)=\frac{2\,(1-m_\rho(\xi))}{\rho\,(1-b(\xi))^2}.
\end{equation}
\end{enumerate}
\end{lemma}

\begin{proof}
(a) Let $u\neq0$ be a fixed point of $T_{\alpha,\rho}$, where $\alpha\neq1$, so that $(\alpha,u)\in\Fix_\rho$. By Theorem~\ref{thm:A}, the point $\xi=\rho(\alpha-1)u/2$ belongs to $E_\rho$, and we have $\alpha=A_\rho(\xi)$, $u=u_\rho(\xi)$ and $T_{\alpha,\rho}'(u)=m_\rho(\xi)$. By \eqref{eq:abrelations}, $u=1-b(\xi)$ and $\alpha u=1-a(\xi)$, that is, $b(\xi)=1-u$ and $a(\xi)=1-\alpha u$. Since $m_\rho=\rho\,ab$, we obtain
\[
T_{\alpha,\rho}'(u)=\rho\,a(\xi)\,b(\xi)=\rho\,(1-u)(1-\alpha u).
\]
\gap

(b) Let $\tau\in\C^*$. If $T_{\alpha,\rho}$, $\alpha\neq1$, has a nonzero fixed point $u$ of multiplier $\tau$, and $\xi$ is as in (a), then $\alpha=A_\rho(\xi)$ and $\tau=m_\rho(\xi)=\sigma(\xi)^2/\rho$. Conversely, if $\xi\in E_\rho$ and $\sigma(\xi)^2=\rho\tau$, then by Theorem~\ref{thm:A} the point $u_\rho(\xi)$ is a nonzero fixed point of $T_{\alpha,\rho}$ for $\alpha=A_\rho(\xi)\in\C\setminus\{1\}$, and its multiplier is $m_\rho(\xi)=\tau$.\gap

(c) The functions $a$ and $b$ are holomorphic on $E_\rho$, and $b\neq1$ there. Differentiating $A_\rho=(1-a)/(1-b)$, we get
\[
A_\rho'=\frac{-a'(1-b)+(1-a)\,b'}{(1-b)^2}=\frac{(b'-a')+(a'b-ab')}{(1-b)^2}.
\]
By \eqref{eq:abrelations}, $b'-a'=2/\rho$. From \eqref{eq:ab} and the product rule,
\[
a'=\frac{(\sigma'-\sigma)\,e^{-\xi}}{\rho}\qquad\text{and}\qquad b'=\frac{(\sigma'+\sigma)\,e^{\xi}}{\rho},
\]
whence
\[
a'b-ab'=\frac{(\sigma'-\sigma)\,\sigma-\sigma\,(\sigma'+\sigma)}{\rho^2}=-\frac{2\sigma^2}{\rho^2}.
\]
Therefore
\[
A_\rho'=\frac{2}{\rho}\cdot\frac{1-\sigma^2/\rho}{(1-b)^2}=\frac{2\,(1-m_\rho)}{\rho\,(1-b)^2}.\qedhere
\]
\end{proof}

\begin{lemma}[A two-point multiplier identity]\label{lem:two}

Let $\rho\in\C^*$.
\begin{enumerate}\itemgap
\item[(a)] Let $u_1\neq u_2$ be nonzero fixed points of $T_{\alpha,\rho}$, $\alpha\in\C\setminus\{1\}$, and let $\xi_j=\rho(\alpha-1)u_j/2$. Then $\xi_1-\xi_2\notin\pi i\Z$ and
\begin{equation}\label{eq:two}
\rho=\frac{\sigma(\xi_1)\,\sigma(\xi_2)}{\sigma(\xi_1-\xi_2)},\quad
T_{\alpha}'(u_1)=\frac{\sigma(\xi_1)\,\sigma(\xi_1-\xi_2)}{\sigma(\xi_2)},\quad
T_{\alpha}'(u_2)=\frac{\sigma(\xi_2)\,\sigma(\xi_1-\xi_2)}{\sigma(\xi_1)} .
\end{equation}
\item[(b)] Conversely, if $\xi_1,\xi_2\in E_\rho$, $\xi_1-\xi_2\notin\pi i\Z$ and $\rho=\sigma(\xi_1)\sigma(\xi_2)/\sigma(\xi_1-\xi_2)$, then $A_\rho(\xi_1)=A_\rho(\xi_2)$.
\end{enumerate}
\end{lemma}

\begin{proof}
Let $\xi_1,\xi_2\in E_\rho$, and write $s_j=\sigma(\xi_j)e^{-\xi_j}$ and $t_j=\sigma(\xi_j)e^{\xi_j}$, so that $t_j\neq\rho$ and $A_\rho(\xi_j)=(\rho-s_j)/(\rho-t_j)$ by \eqref{eq:Au}. Then $A_\rho(\xi_1)=A_\rho(\xi_2)$ if and only if $(\rho-s_1)(\rho-t_2)=(\rho-s_2)(\rho-t_1)$, that is, $\rho\,(t_1-s_1-t_2+s_2)=s_2t_1-s_1t_2$. Since $t_j-s_j=2\sigma(\xi_j)\sinh\xi_j=2\xi_j$ and $s_2t_1-s_1t_2=2\sigma(\xi_1)\sigma(\xi_2)\sinh(\xi_1-\xi_2)$, this means that
\begin{equation}\label{eq:twoA}
\rho\,(\xi_1-\xi_2)=\sigma(\xi_1)\,\sigma(\xi_2)\,\sinh(\xi_1-\xi_2).
\end{equation}
In (a), Theorem~\ref{thm:A} shows that $\xi_1\neq\xi_2$ are points of $E_\rho$ with $A_\rho(\xi_1)=A_\rho(\xi_2)=\alpha$, so \eqref{eq:twoA} holds. Its left-hand side is not zero, hence $\sinh(\xi_1-\xi_2)\neq0$; this gives $\xi_1-\xi_2\notin\pi i\Z$ and the formula for $\rho$, and the other two formulas follow from $T_{\alpha}'(u_j)=\sigma(\xi_j)^2/\rho$. In (b), the hypothesis on $\rho$ is \eqref{eq:twoA}, and therefore $A_\rho(\xi_1)=A_\rho(\xi_2)$.
\end{proof}

By \eqref{eq:two}, $T_\alpha'(u_1)\,T_\alpha'(u_2)=\sigma(\xi_1-\xi_2)^2$, and by Theorem~\ref{thm:A}, $T_\alpha'(0)\,T_\alpha'(u_1)=\sigma(\xi_1)^2$. Thus $T_\alpha'(u)\,T_\alpha'(u')=\sigma\bigl(\rho(\alpha-1)(u-u')/2\bigr)^2$ for any two distinct fixed points $u,u'$ of $T_\alpha$.

\begin{remark}\label{ex:sharp}
By Theorem~\ref{thm:A}, $T_{\alpha,\rho}$ has a nonzero fixed point with the same multiplier $\rho$ as the fixed point $0$ if and only if $\alpha=A_\rho(\xi)$ for some $\xi\in E_\rho$ with $\sigma(\xi)=\pm\rho$. If $\sigma(\xi)=\rho$, then \eqref{eq:Au} gives $\alpha=-e^{-\xi}$ and $u_\rho(\xi)=1+1/\alpha$; similarly $\sigma(\xi)=-\rho$ gives $\alpha=e^{-\xi}$ and $u_\rho(\xi)=1+1/\alpha$. For $\rho=1/8$ these are the parameters $\alpha\neq-1$ of \cite[Remark~4.4]{ABF}, for which $z\mapsto-z+1+1/\alpha$ is a symmetry of $T_\alpha$ exchanging the two fixed points. For $\rho\in(0,1)$ the equation $\sigma(\xi)=\rho$ has a unique positive solution $\xi_\sharp$, and we put $\alpha_\sharp(\rho)=-e^{-\xi_\sharp}$. For $\rho=1/8$ we find $\xi_\sharp=4.2103562\ldots$ and $\alpha_\sharp=-0.0148410799\ldots$, the special real parameter of \cite[Remark~4.5]{ABF}.
\end{remark}

\begin{remark}\label{rem:CJK}
In \cite{CJK22,CJK23} the same maps are written as
\[
f_{\lambda}(z)=\frac{e^{z}-e^{-z}}{\dfrac{e^{z}}{\lambda}-\dfrac{e^{-z}}{\mu}},
\]
where $1/\lambda-1/\mu=2/\rho$; the asymptotic values are $\lambda$ and $\mu$, and $f_\lambda'(0)=\rho$. With $\alpha=\mu/\lambda$ one has $2\mu=\rho(\alpha-1)$ and $f_\lambda(\mu z)=\mu\,T_{\alpha,\rho}(z)$, so that $z\mapsto\mu z$ conjugates $T_{\alpha,\rho}$ to $f_\lambda$ and maps $1/\alpha$ to $\lambda$. The parameters are related by
\begin{equation}\label{eq:CJKcoordinate}
\lambda=\frac{\rho(\alpha-1)}{2\alpha},
\end{equation}
the set $\T_\rho$ corresponds to the set $\mathcal M_\lambda$ of \cite{CJK23}, and the virtual centre $\alpha=0$ to $\lambda=\infty$.
\end{remark}

\section{Conformal uniformisation of the main shell component}\label{sec:uniformisation}

For $\rho\in\D^*$ we write $\kappa=1/|\rho|$ and $c_\rho=\frac12\log\kappa$, and we let
\[
\Omega_\rho=\bigl\{\xi\in\C:\ \re\xi>0,\ |\sigma(\xi)|^2<|\rho|\bigr\}\qquad\red{\text{and}}\qquad H_\rho=\bigl\{\zeta\in\C:\ \re\zeta>c_\rho\bigr\}.
\]
Finally, $L(\xi)=\log(\sinh\xi/\xi)$ denotes the branch of the logarithm on $\{\re\xi>0\}$ that is real on $(0,\infty)$.

\begin{lemma}\label{lem:tanh}
All solutions of $\tanh\xi=\xi$ lie on the imaginary axis.
\end{lemma}

\begin{proof}
Suppose that $\tanh\xi=\xi$ with $\xi=x+iy$ and $x\neq0$. We use the identity
\[
\tanh(x+iy)=\frac{\sinh2x+i\sin2y}{\cosh2x+\cos2y},
\]
whose denominator $D:=\cosh2x+\cos2y$ is positive because $x\neq0$. Comparing real and imaginary parts gives $\sinh2x=xD$ and $\sin2y=yD$. If $y\neq0$, this yields $\sinh(2x)/(2x)=D/2=\sin(2y)/(2y)$, which is impossible because the left-hand side is greater than $1$ and the right-hand side is at most $1$ in modulus. If $y=0$, we get $\tanh x=x$ with $x\neq0$, which is impossible as well.
\end{proof}

In Lemmas~\ref{lem:Omega}, \ref{lem:L} and~\ref{lem:noexceptional} we assume that $\rho\in\D^*$, so that $\kappa>1$. Note that for $\xi=x+iy$,
\begin{equation}\label{eq:modulus}
|\sinh\xi|^2=\sinh^2x+\sin^2y,\quad\text{so that}\quad |\sigma(\xi)|^2<|\rho|\iff \sinh^2x+\sin^2y>\kappa\,(x^2+y^2).
\end{equation}

\begin{lemma}[Geometry of the uniformising domain]\label{lem:Omega}

There is an even real-analytic function $X=X_\kappa:\R\to(0,\infty)$ such that
\[
\Omega_\rho=\{x+iy:\ x>X(y)\}\qquad\text{and}\qquad \partial\Omega_\rho=\{X(y)+iy:\ y\in\R\}.
\]
In particular $\Omega_\rho$ is simply connected, and its closure is contained in $\{\re\xi\ge x_\kappa\}$, where $x_\kappa>0$ is the unique positive solution of $\sinh 2x=2\kappa x$.
\end{lemma}

\begin{proof}
Let
\[
F(x,y)=\sinh^2x+\sin^2y-\kappa\,(x^2+y^2).
\]
Then $\partial_xF=\sinh2x-2\kappa x$, and since $\sinh(2x)/(2x)$ increases from $1$ to $\infty$ on $(0,\infty)$ and $\kappa>1$, we have $\partial_xF<0$ on $(0,x_\kappa)$ and $\partial_xF>0$ on $(x_\kappa,\infty)$. Fix $y\in\R$. Since $F(0,y)=\sin^2y-\kappa y^2\le0$, the function $F(\cdot,y)$ is negative on $(0,x_\kappa]$; on $[x_\kappa,\infty)$ it increases strictly to $+\infty$. Hence it has a unique zero $X(y)$ in $(0,\infty)$, we have $X(y)>x_\kappa$, and $F(x,y)>0$ if and only if $x>X(y)$. By \eqref{eq:modulus} this is the description of $\Omega_\rho$. The function $X$ is real-analytic by the implicit function theorem, because $\partial_xF(X(y),y)>0$, and it is even because $F$ is even in $y$. Finally $(x,y)\mapsto(x-X(y),y)$ is a homeomorphism of $\Omega_\rho$ onto a half-plane.
\end{proof}

\begin{lemma}[Conformality of the logarithmic coordinate]\label{lem:L}

The function $L(\xi)=\log(\sinh\xi/\xi)$ maps $\Omega_\rho$ conformally onto $H_\rho$.
\end{lemma}

\begin{proof}
On the right half-plane $\{\re\xi>0\}$ the function $\sinh\xi/\xi$ is holomorphic and has no zeros, and
\begin{equation}\label{eq:Lformula}
L(\xi)=\xi-\log2-\Log\xi+\Log\bigl(1-e^{-2\xi}\bigr),
\end{equation}
with principal branches, is a holomorphic logarithm of it which is real on $(0,\infty)$; note that $\re\xi>0$ and $\re(1-e^{-2\xi})>0$. Since $\re L=-\log|\sigma|$, we have
\[
\Omega_\rho=\{\re\xi>0:\ \re L(\xi)>c\}
\]
with $c:=\frac12\log\kappa$, so $L(\Omega_\rho)\subset H_\rho$.\gap

Next, $L'(\xi)=\coth\xi-1/\xi$ vanishes only if $\tanh\xi=\xi$, so $L'$ has no zeros in the right half-plane by Lemma~\ref{lem:tanh}; thus $L$ is a local homeomorphism.\gap

We claim that $L:\Omega_\rho\to H_\rho$ is proper. Let $K\subset H_\rho$ be compact, say $c_1\le\re\zeta\le c_2$ and $|\im\zeta|\le M$ on $K$, with $c_1>c$. Let $\xi=x+iy\in\Omega_\rho$ with $L(\xi)\in K$. By \eqref{eq:Lformula}, $|\im L(\xi)-y|<\pi$, hence $|y|<M+\pi$. Also by \eqref{eq:Lformula}, and since $x>x_\kappa$ by Lemma~\ref{lem:Omega},
\[
c_2\ \ge\ \re L(\xi)\ \ge\ x-\log2-\log(x+M+\pi)+\log\bigl(1-e^{-2x_\kappa}\bigr),
\]
which bounds $x$ from above. Thus $L^{-1}(K)\cap\Omega_\rho$ is bounded. It is closed in $\C$: if $\xi_n\to\xi$ with $\xi_n\in\Omega_\rho$ and $L(\xi_n)\in K$, then $\re\xi\ge x_\kappa>0$ and $\re L(\xi)\ge c_1>c$, so $\xi\in\Omega_\rho$ and $L(\xi)\in K$. This proves the claim.\gap

A proper local homeomorphism between connected, locally compact Hausdorff spaces is a covering map. Since $H_\rho$ is simply connected and $\Omega_\rho$ is connected, $L:\Omega_\rho\to H_\rho$ is a homeomorphism, hence a conformal isomorphism.
\end{proof}

\begin{lemma}\label{lem:noexceptional}
$\Omega_\rho\cup(-\Omega_\rho)\subset E_\rho$, and $A_\rho$ has neither zeros nor poles on $\Omega_\rho\cup(-\Omega_\rho)$.
\end{lemma}

\begin{proof}
Since $\sigma$ is even, $-\Omega_\rho=\{\re\xi<0:\ |\sigma(\xi)|^2<|\rho|\}$, and by the symmetry $a(-\xi)=b(\xi)$ it is enough to show that $a(\xi)\neq1$ and $b(\xi)\neq1$ for $\xi\in\Omega_\rho$. Let $\xi\in\Omega_\rho$; then $\xi\notin\pi i\Z$ and $|m_\rho(\xi)|<1$. Suppose that $a(\xi)=1$. Then $b(\xi)=e^{2\xi}\neq1$, so $\xi\in E_\rho$, and by Theorem~\ref{thm:A} the map $T_0$ has the fixed point $u_\rho(\xi)\neq0$ with multiplier $m_\rho(\xi)$, contradicting Lemma~\ref{lem:cycles}(a). Suppose that $b(\xi)=1$. Then $a(-\xi)=1$ and $b(-\xi)=a(\xi)=e^{-2\xi}\neq1$, so $-\xi\in E_\rho$ and $T_0$ has the nonzero fixed point $u_\rho(-\xi)$ with multiplier $m_\rho(-\xi)=m_\rho(\xi)$, again a contradiction. Thus $\Omega_\rho\subset E_\rho$, and $A_\rho=(1-a)/(1-b)$ is finite and nonzero on $\Omega_\rho$.
\end{proof}

The preceding parametrisation converts the dynamical
condition of attraction into the geometric inequality
\[
|\sigma(\xi)|^2<|\rho|.
\]
The central problem is therefore to understand the
geometry of the domain determined by this inequality
and the global mapping properties of $A_\rho$ on it.
The following theorem provides the required
conformal description.

\begin{theorem}\label{thm:B}
Let $\rho\in\D^*$.
\begin{enumerate}\itemgap
\item[(a)] $\Omega_\rho$ is a simply connected domain, of the form $\{x+iy:\ x>X(y)\}$ for an even real-analytic function $X:\R\to(0,\infty)$ depending only on $|\rho|$, and $L$ maps $\Omega_\rho$ conformally onto the half-plane $H_\rho$.
\item[(b)] $A_\rho$ is holomorphic and injective on $\Omega_\rho$, and $A_\rho(\Omega_\rho)=S_1(\rho)$. For $\alpha=A_\rho(\xi)$ with $\xi\in\Omega_\rho$, the attracting fixed point of $T_{\alpha,\rho}$ that attracts $1/\alpha$ is $u_\rho(\xi)$, and its multiplier is $\sigma(\xi)^2/\rho$.
\item[(c)] Consequently $S_1(\rho)$ is a simply connected domain, $\Psi_\rho=A_\rho\circ L^{-1}:H_\rho\to S_1(\rho)$ is a Riemann map, and the multiplier map $\nu:S_1(\rho)\to\D^*$ satisfies $\nu(\Psi_\rho(\zeta))=e^{-2\zeta}/\rho$; in particular $\nu$ is a universal covering. Moreover $A_\rho(\xi)\to0$ as $\xi\to\infty$ in $\Omega_\rho$, so that $0\in\partial S_1(\rho)$.
\item[(d)] The set of all $\alpha\in\C\setminus\{0,1\}$ for which $T_{\alpha,\rho}$ has an attracting fixed point other than $0$ is the disjoint union of $S_1(\rho)$ and $1/S_1(\rho)=A_\rho(-\Omega_\rho)$; on $1/S_1(\rho)$ the nonzero attracting fixed point attracts the asymptotic value $1$.
\end{enumerate}
\end{theorem}

\begin{figure}[t]
\centering
\includegraphics[width=\textwidth]{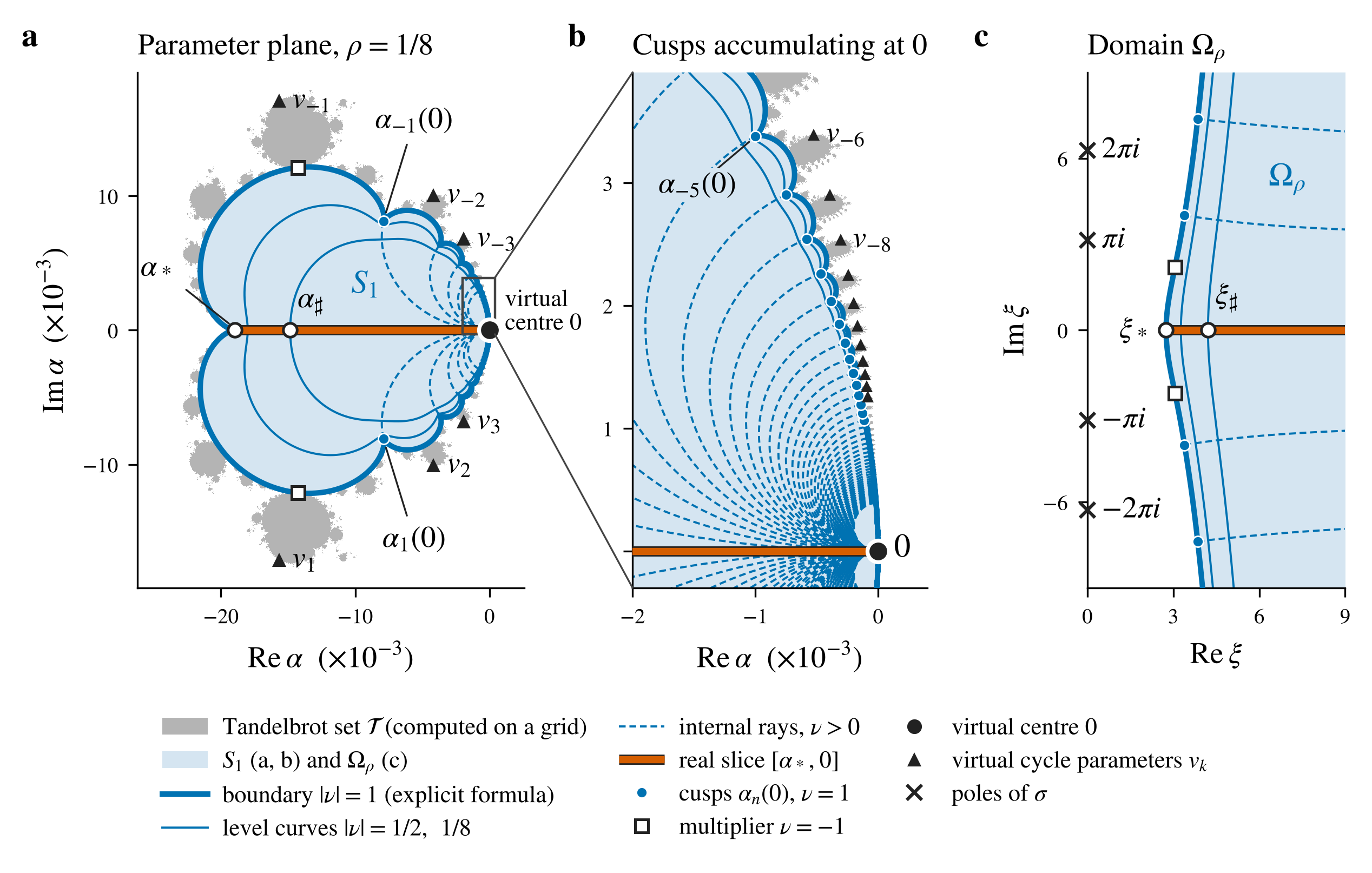}
\caption{The case $\rho=1/8$. (a) The Tandelbrot set $\T$ (grey, computed by iterating $1/\alpha$ on a grid) and the main component $S_1$ (shaded), whose boundary is the curve $\gamma=A_\rho(\partial\Omega_\rho)$ (thick) together with the virtual centre $0$ (large filled dot; Proposition~\ref{prop:boundary}). Thin solid curves: the level curves $|\nu|=1/2$ and $|\nu|=1/8$ of the multiplier; dashed: internal rays on which $\nu>0$, ending at the cusps $\alpha_n(0)$ (small dots), of which $\alpha_{\pm1}(0)$ are labelled. The thick segment on the real axis is the real slice $[\alpha_*,0]$ of Theorem~\ref{thm:C}; $\alpha_\sharp$ is the symmetric parameter of Remark~\ref{ex:sharp}; squares mark the parameters $\alpha_0(1/2)$ and $\alpha_{-1}(1/2)$ of multiplier $-1$ (Remark~\ref{rem:numerics}); triangles mark the virtual cycle parameters $v_k$ of Proposition~\ref{prop:virtual}. (b) Enlargement of the boxed region of (a): the cusps and the parameters $v_k$ accumulate at the virtual centre. (c) The domain $\Omega_\rho$ of Theorem~\ref{thm:B} (shaded) with the corresponding curves and points; crosses mark the poles of $\sigma$. All curves and marked points come from the explicit formulas.}
\label{fig:main}
\end{figure}

\begin{proof}[Proof of Theorem~\ref{thm:B}]
Part (a) is Lemmas~\ref{lem:Omega} and~\ref{lem:L}. Put $P=A_\rho(\Omega_\rho)$.\gap

\emph{The period one locus.} Let $\xi\in\Omega_\rho\cup(-\Omega_\rho)$. By Lemma~\ref{lem:noexceptional} and Theorem~\ref{thm:A}, $\alpha=A_\rho(\xi)\in\C\setminus\{0,1\}$ and $u_\rho(\xi)$ is a nonzero fixed point of $T_\alpha$ with multiplier $m_\rho(\xi)$, which is attracting. Conversely, let $\alpha\in\C\setminus\{0,1\}$ and let $p\neq0$ be an attracting fixed point of $T_\alpha$. By Theorem~\ref{thm:A}, $\xi:=\rho(\alpha-1)p/2\in E_\rho$, $\alpha=A_\rho(\xi)$ and $|\sigma(\xi)|^2<|\rho|$. The point $\xi$ is not on the imaginary axis, because $|\sigma(iy)|=|y/\sin y|\ge1>|\rho|^{1/2}$ for $y\in\R\setminus\pi\Z$. Hence $\xi\in\Omega_\rho\cup(-\Omega_\rho)$. Since $A_\rho(-\xi)=1/A_\rho(\xi)$, we have shown that the set of $\alpha\in\C\setminus\{0,1\}$ for which $T_\alpha$ has an attracting fixed point other than $0$ equals $P\cup(1/P)$, where $1/P=A_\rho(-\Omega_\rho)$.\gap

\emph{Injectivity.} Suppose that $A_\rho(\xi)=A_\rho(\xi')=\alpha$ with $\xi\neq\xi'$ in $\Omega_\rho\cup(-\Omega_\rho)$. By Theorem~\ref{thm:A}, $u_\rho(\xi)\neq u_\rho(\xi')$, so $T_\alpha$ has two distinct attracting fixed points different from $0$, contradicting Lemma~\ref{lem:cycles}(b). Hence $A_\rho$ is injective on $\Omega_\rho\cup(-\Omega_\rho)$. In particular $P\cap(1/P)=\varnothing$, and $A_\rho$ maps $\Omega_\rho$ conformally onto $P$, which is therefore a simply connected domain.\gap

\emph{$P=S_1(\rho)$.} For $\alpha=A_\rho(\xi)\in P$ write $p(\alpha)=u_\rho(\xi)$; this is a continuous function on $P$. By Lemma~\ref{lem:cycles}(b), $P$ is the disjoint union of the sets $P_1$ and $P_0$ of those $\alpha\in P$ for which $1/\alpha$ lies in the basin of $p(\alpha)$, respectively in the basin of $0$, and $1$ lies in the other basin. Both sets are open by Lemma~\ref{lem:stability}. We show that $P_1\neq\varnothing$; since $P$ is connected, this gives $P=P_1$. For real $\xi\to+\infty$ we have $\xi\in\Omega_\rho$, $\sigma(\xi)e^{-\xi}\to0$ and $\sigma(\xi)e^{\xi}=2\xi/(1-e^{-2\xi})\to\infty$, hence $A_\rho(\xi)\to0$. On the other hand, the asymptotic value $1$ of $T_0$ lies in the basin of $0$, being the only finite singular value of $T_0$ (see the fact quoted before Lemma~\ref{lem:cycles}); so by Lemma~\ref{lem:stability} (applied with $\alpha_0=0$, $p\equiv0$ and $v\equiv1$) the point $1$ lies in the basin of $0$ for $T_\alpha$ whenever $|\alpha|$ is small. Thus $A_\rho(\xi)\in P_1$ for large real $\xi$. We conclude that $P\subset S_1(\rho)$.\gap

Let now $\alpha\in1/P$. Then $1/\alpha\in P=P_1$, so for the map $T_{1/\alpha}$ the asymptotic value $1$ lies in the basin of $0$. By Lemma~\ref{lem:basic}(c), the map $z\mapsto\alpha z$ conjugates $T_\alpha$ to $T_{1/\alpha}$, fixes $0$ and sends $1/\alpha$ to $1$. Hence $1/\alpha$ lies in the basin of $0$ for $T_\alpha$, the value $1$ is attracted to the nonzero attracting fixed point, and $\alpha\notin S_1(\rho)$. Since $S_1(\rho)\subset P\cup(1/P)$, we obtain $S_1(\rho)=P$. This proves (b) and (d).\gap

\emph{The multiplier map.} For $\xi\in\Omega_\rho$ we have $\nu(A_\rho(\xi))=m_\rho(\xi)=\sigma(\xi)^2/\rho=e^{-2L(\xi)}/\rho$. Hence $\nu\circ\Psi_\rho(\zeta)=e^{-2\zeta}/\rho$ on $H_\rho$, and $\zeta\mapsto e^{-2\zeta}/\rho$ is a universal covering of $\D^*$ by the half-plane $H_\rho$. Finally, let $\xi\to\infty$ in $\Omega_\rho$. Then $|\sigma(\xi)e^{-\xi}|<|\rho|^{1/2}$, while
\[
|\sigma(\xi)e^{\xi}|=\frac{2|\xi|}{|1-e^{-2\xi}|}\ge|\xi|\to\infty.
\]
Hence $A_\rho(\xi)\to0$ by \eqref{eq:Au}. Since $0\notin S_1(\rho)$, we get $0\in\partial S_1(\rho)$. This proves (c).
\end{proof}

\begin{remark}\label{rem:ABF}
For $\rho=1/8$ we have $\T_{1/8}=\T\setminus\{0\}$: for $\alpha=0$ the ``asymptotic value'' $1/\alpha=\infty$ is the essential singularity of the entire map $T_0$, and the parameter $0$ belongs to $\T$ because $\T$ is compact and $0$ lies in the closure of the main component \cite[Section~4.4]{ABF}. The main component $S_1$ of \cite{ABF} is the component of the interior of $\T$ containing the parameter $\alpha_\sharp$ of Remark~\ref{ex:sharp}; it consists of parameters for which $1/\alpha$ is attracted to an attracting fixed point different from $0$ \cite[Theorem~4.20 and Section~4.4]{ABF}, so that $S_1\subset S_1(1/8)$. Conversely, by Theorem~\ref{thm:B} the set $S_1(1/8)$ is connected, open and contained in $\T$, and it contains $\alpha_\sharp=A_\rho(\xi_\sharp)$ because $\sigma(\xi_\sharp)^2=\rho^2<\rho$; hence $S_1(1/8)=S_1$.
\end{remark}

\section{Boundary geometry and fixed-point rigidity}\label{sec:boundary}

Having obtained a conformal model for the interior
of the main shell component, we turn to its boundary.
The representation of the multiplier in the
logarithmic coordinate allows us to prescribe its
argument explicitly.
In particular, it provides a natural enumeration
of the parabolic parameters and permits a quantitative
description of their accumulation at the virtual centre.

\begin{proposition}\label{prop:boundary}
Let $\rho\in\D^*$, and for $y\in\R$ let $\gamma(y)=A_\rho(X(y)+iy)$ and $\ell(y)=\im L(X(y)+iy)$.
\begin{enumerate}\itemgap
\item[(a)] $\gamma:\R\to\C^*$ is real-analytic, $\gamma(y)\to0$ as $y\to\pm\infty$, and $\partial S_1(\rho)=\gamma(\R)\cup\{0\}$.
\item[(b)] $\ell$ is an increasing real-analytic diffeomorphism of $\R$ onto $\R$, and $T_{\gamma(y)}$ has the indifferent fixed point $u_\rho(X(y)+iy)$, of multiplier $e^{-i(\Arg\rho+2\ell(y))}$. Hence, for $\theta\in\R$, the points of $\gamma$ at which this multiplier equals $e^{2\pi i\theta}$ are the parameters
\begin{gather*}
\alpha_n(\theta)=A_\rho(\xi_n(\theta)),\quad n\in\Z,\qquad\text{where }\ \xi_n(\theta)\in\partial\Omega_\rho\ \text{ and}\\
L(\xi_n(\theta))=-\frac12\bigl(\Log\rho+2\pi i(n+\theta)\bigr).
\end{gather*}
\item[(c)] $\gamma'(y)=0$ if and only if $X(y)+iy=\xi_n(0)$ for some $n\in\Z$. These points are simple critical points of $A_\rho$, so that $\gamma$ has a cusp at each parameter $\alpha_n(0)$ and is a regular curve elsewhere.
\item[(d)] As $|n|\to\infty$, uniformly for $\theta\in[0,1]$,
\[
\alpha_n(\theta)=\frac{\rho}{\Log\rho+2\pi i(n+\theta)}\,\Bigl(1+O\Bigl(\frac{\log|n|}{|n|}\Bigr)\Bigr).
\]
\end{enumerate}
\end{proposition}

\begin{proof}[Proof of Proposition~\ref{prop:boundary}]
(a) Let $\xi=x+iy\in\partial\Omega_\rho$. Then $|\sigma(\xi)|^2=|\rho|$, so by \eqref{eq:ab}, $|b(\xi)|=\kappa^{1/2}e^{x}>1$ and $|a(\xi)|=\kappa^{1/2}e^{-x}$. Since $2\log\kappa>1-\kappa^{-2}$, we have $\sinh(\log\kappa)<\kappa\log\kappa$ and hence $x_\kappa>\frac12\log\kappa$; as $x>x_\kappa$ by Lemma~\ref{lem:Omega}, we get $|a(\xi)|<1$. Thus $\partial\Omega_\rho\subset E_\rho$, and $A_\rho=(1-a)/(1-b)$ is finite and nonzero on $\partial\Omega_\rho$, so $\gamma$ is real-analytic with values in $\C^*$. The estimates at the end of the proof of Theorem~\ref{thm:B} hold on $\overline{\Omega_\rho}$, so $A_\rho(\xi)\to0$ as $\xi\to\infty$ in $\overline{\Omega_\rho}$.\gap

Let $\alpha\in\partial S_1(\rho)$, and write $\alpha=\lim A_\rho(\xi_k)$ with $\xi_k\in\Omega_\rho$. If $(\xi_k)$ is unbounded, then $\alpha=0$. Otherwise we may assume that $\xi_k\to\xi\in\overline{\Omega_\rho}$; then $\alpha=A_\rho(\xi)$, and $\xi\notin\Omega_\rho$ because $S_1(\rho)$ is open, so $\alpha\in\gamma(\R)$. Conversely, $0\in\partial S_1(\rho)$ by Theorem~\ref{thm:B}, and every point $\gamma(y)=A_\rho(\xi)$, $\xi\in\partial\Omega_\rho$, lies in the closure of $S_1(\rho)$. Suppose that $\gamma(y)=A_\rho(\xi')$ for some $\xi'\in\Omega_\rho$, and choose disjoint open neighbourhoods $U$ of $\xi$ and $V\subset\Omega_\rho$ of $\xi'$. Since $A_\rho$ is an open map, $U\cap A_\rho^{-1}(A_\rho(V))$ is a neighbourhood of $\xi$, so it contains a point of $\Omega_\rho$; this contradicts the injectivity of $A_\rho$ on $\Omega_\rho$. Hence $\gamma(y)\in\partial S_1(\rho)$.\gap

(b) By Lemma~\ref{lem:tanh}, $L'$ has no zeros in the right half-plane, and $\re L=c_\rho$ on $\partial\Omega_\rho$. Differentiating $L(X(y)+iy)=c_\rho+i\ell(y)$ gives $i\ell'(y)=L'(\xi)\,(X'(y)+i)\neq0$, so $\ell$ is strictly monotone; since $|\ell(y)-y|<\pi$ by \eqref{eq:Lformula}, it is an increasing diffeomorphism of $\R$ onto $\R$. By Theorem~\ref{thm:A}, $u_\rho(\xi)$ is a fixed point of $T_{\gamma(y)}$ of multiplier $m_\rho(\xi)=e^{-2L(\xi)}/\rho=e^{-i(\Arg\rho+2\ell(y))}$. This equals $e^{2\pi i\theta}$ if and only if
\[
\ell(y)=-\frac12\Arg\rho-\pi(n+\theta)\qquad\text{for some }n\in\Z,
\]
that is,
\[
L(\xi)=c_\rho+i\ell(y)=-\frac12\bigl(\Log\rho+2\pi i(n+\theta)\bigr).
\]
\gap

(c) We have $\gamma'(y)=A_\rho'(\xi)\,(X'(y)+i)$, and by \eqref{eq:Aprime}, $A_\rho'(\xi)=0$ if and only if $m_\rho(\xi)=1$. At such a point \eqref{eq:Aprime} gives $A_\rho''=-2m_\rho'/(\rho(1-b)^2)$, and $m_\rho'=-2L'm_\rho\neq0$.\gap

(d) Let $\xi=x+iy=\xi_n(\theta)$ and $\zeta=L(\xi)$, so that $-2\zeta=\Log\rho+2\pi i(n+\theta)$. Since $|\sinh\xi|^2=\kappa|\xi|^2$ on $\partial\Omega_\rho$, \eqref{eq:modulus} gives $e^{-2x}=O(|\xi|^{-2})$. By \eqref{eq:Lformula},
\[
\xi=\zeta+\log2+\Log\xi+O(|\xi|^{-2}),
\]
hence
\[
\xi=\zeta\,\Bigl(1+O\Bigl(\frac{\log|\zeta|}{|\zeta|}\Bigr)\Bigr)\qquad\text{as }|n|\to\infty.
\]
By \eqref{eq:ab}, $|a(\xi)|=\kappa^{1/2}e^{-x}=O(1/|\xi|)$ and $b(\xi)=(2\xi/\rho)(1+O(|\xi|^{-2}))$. Therefore
\[
\alpha_n(\theta)=\frac{1-a(\xi)}{1-b(\xi)}=-\frac{\rho}{2\xi}\Bigl(1+O\Bigl(\frac1{|\xi|}\Bigr)\Bigr)=-\frac{\rho}{2\zeta}\Bigl(1+O\Bigl(\frac{\log|\zeta|}{|\zeta|}\Bigr)\Bigr).\qedhere
\]
\end{proof}

Figure~\ref{fig:main} illustrates the
correspondence between the uniformising domain
$\Omega_\rho$ and the main shell component.
The level curves of the multiplier and the internal
rays are mapped into the parameter plane by $A_\rho$.
The accumulation of the cusps near the virtual centre
is consistent with the asymptotic relation
\[
\alpha_n(0)\sim\frac{\rho}{2\pi in},
\qquad |n|\to\infty.
\]

The preceding proposition provides a real-analytic
parametrisation of the boundary away from the
virtual centre. A crucial issue remains.
Distinct points of the parametrising curve may,
a priori, have the same image under $A_\rho$.

Such an identification would produce two distinct
non-repelling fixed points in addition to the
attracting fixed point at the origin.
The following rigidity theorem excludes this
possibility and constitutes the main dynamical
ingredient in our proof of the Jordan curve property.

\begin{theorem}\label{thm:FS}
Let $\rho\in\D^*$ and $\alpha\in\C\setminus\{1\}$. Then $T_{\alpha,\rho}$ has at most one fixed point $u\neq0$ with $|T_{\alpha,\rho}'(u)|\le1$.
\end{theorem}

\begin{proof}
We argue by contradiction. The proof consists of
four steps.

\medskip
\noindent
\textit{Step 1. Relations between the two multipliers.}
Suppose that $u_1\neq u_2$ are nonzero fixed points of $T_{\alpha,\rho}$ with $|T_{\alpha,\rho}'(u_j)|\le1$, and let $\eta_j=\rho(\alpha-1)u_j/2$. By Theorem~\ref{thm:A}, $\eta_j\in E_\rho$ and $|\sigma(\eta_j)|^2\le|\rho|<1$; since $|\sigma(iy)|=|y/\sin y|\ge1$ for $y\in\R\setminus\pi\Z$, the points $\eta_1,\eta_2$ do not lie on the imaginary axis. Put $\eta=\eta_1-\eta_2$ and $\omega=\sigma(\eta_1)/\sigma(\eta_2)$. By Lemma~\ref{lem:two}(a), $\eta\notin\pi i\Z$ and
\begin{equation}\label{eq:FSstart}
\rho=\frac{\sigma(\eta_1)\,\sigma(\eta_2)}{\sigma(\eta)},\qquad T_{\alpha,\rho}'(u_1)=\omega\,\sigma(\eta),\qquad T_{\alpha,\rho}'(u_2)=\frac{\sigma(\eta)}{\omega}.
\end{equation}
The purpose of the following deformation is to
preserve the ratio of the two multipliers while
decreasing their moduli simultaneously.
Allowing the distinguished multiplier $\rho$ to vary
provides the additional freedom required for this
construction.

\medskip
\noindent
\textit{Step 2. A local holomorphic deformation.}
The derivative $\sigma'(\xi)=(\sinh\xi-\xi\cosh\xi)/\sinh^2\xi$ vanishes only if $\tanh\xi=\xi$, hence only on the imaginary axis (Lemma~\ref{lem:tanh}). Thus $\sigma'(\eta_1)\neq0$, so that $\sigma$ has a holomorphic inverse near $\eta_1$, and there are a disc $\Delta$ centred at $\eta_2$ and a holomorphic function $\varphi$ on $\Delta$ such that $\varphi(\eta_2)=\eta_1$ and $\sigma(\varphi(t))=\omega\,\sigma(t)$ for $t\in\Delta$. Let
\[
f(t)=\sigma(\varphi(t)-t)\qquad\text{and}\qquad R(t)=\frac{\sigma(\varphi(t))\,\sigma(t)}{f(t)},
\]
so that $f(\eta_2)=\sigma(\eta)$ and $R(\eta_2)=\rho$. Shrinking $\Delta$, we may assume that for all $t\in\Delta$ the points $t$, $\varphi(t)$ and $\varphi(t)-t$ do not belong to $\pi i\Z$, so that $f$ and $R$ are holomorphic on $\Delta$, that $R(t)\in\D^*$, and that $t,\varphi(t)\in E_{R(t)}$: these conditions hold for $t=\eta_2$, and they are open.

\medskip
\noindent
\textit{Step 3. Simultaneous decrease of the
multiplier moduli.}
The function $f$ is not constant. Otherwise the continuous function $t\mapsto\varphi(t)-t$ would take its values in the discrete set $\sigma^{-1}(\sigma(\eta))$, so that $\varphi(t)=t+\eta$ on $\Delta$, and $\sigma(t+\eta)=\omega\,\sigma(t)$ for $t\in\Delta$, hence for all $t\in\C$. This is impossible, because $\sigma$ has a pole at $\pi i$, while $t\mapsto\sigma(t+\eta)$ is holomorphic at $\pi i$, as $\pi i+\eta\notin\pi i\Z$.\gap

By the open mapping theorem there is therefore a point $t\in\Delta$ with $|f(t)|<|f(\eta_2)|=|\sigma(\eta)|$. Put $\rho'=R(t)$, $\xi_1=\varphi(t)$ and $\xi_2=t$. By Lemma~\ref{lem:two}(b) and Theorem~\ref{thm:A}, $\alpha':=A_{\rho'}(\xi_1)=A_{\rho'}(\xi_2)\in\C\setminus\{1\}$, and $u_{\rho'}(\xi_1)\neq u_{\rho'}(\xi_2)$ are nonzero fixed points of $T_{\alpha',\rho'}$, with multipliers $\sigma(\xi_1)^2/\rho'=\omega f(t)$ and $\sigma(\xi_2)^2/\rho'=f(t)/\omega$. By \eqref{eq:FSstart} and the choice of $t$, the moduli of these multipliers are smaller than $|T_{\alpha,\rho}'(u_1)|\le1$ and $|T_{\alpha,\rho}'(u_2)|\le1$, respectively.

\medskip
\noindent
\textit{Step 4. Contradiction with the number of
singular values.}
Since also $|\rho'|<1$, the map $T_{\alpha',\rho'}$ has three attracting fixed points, namely $0$, $u_{\rho'}(\xi_1)$ and $u_{\rho'}(\xi_2)$. This contradicts Lemma~\ref{lem:cycles}, applied with $\rho'$ in place of $\rho$: part (a) if $\alpha'=0$, and part (b) otherwise.
\end{proof}

\begin{corollary}\label{cor:jordan}
Let $\rho\in\D^*$. Then $A_\rho$ is injective on $\overline{\Omega_\rho}$. Consequently the curve $\gamma$ of Proposition~\ref{prop:boundary} is injective, $\partial S_1(\rho)=\gamma(\R)\cup\{0\}$ is a Jordan curve, the parameters $\alpha_n(\theta)$ with $n\in\Z$ and $\theta\in[0,1)$ are pairwise distinct, and the Riemann map $\Psi_\rho$ extends to a homeomorphism of $\overline{H_\rho}\cup\{\infty\}$ onto $\overline{S_1(\rho)}$.
\end{corollary}

\begin{proof}[Proof of Corollary~\ref{cor:jordan}]
By Lemma~\ref{lem:noexceptional} and the proof of Proposition~\ref{prop:boundary}(a), $\overline{\Omega_\rho}\subset E_\rho$. Suppose that $A_\rho(\xi)=A_\rho(\xi')=\alpha$ for distinct points $\xi,\xi'\in\overline{\Omega_\rho}$. By Theorem~\ref{thm:A}, $\alpha\neq1$, and $u_\rho(\xi)\neq u_\rho(\xi')$ are nonzero fixed points of $T_\alpha$ whose multipliers $m_\rho(\xi)$ and $m_\rho(\xi')$ have modulus at most $1$, because $|\sigma|^2\le|\rho|$ on $\overline{\Omega_\rho}$. This contradicts Theorem~\ref{thm:FS}. Hence $A_\rho$ is injective on $\overline{\Omega_\rho}$, and so is $\gamma$. By Proposition~\ref{prop:boundary}(a), the map $y\mapsto\gamma(y)$, $\infty\mapsto0$, is then a continuous bijection of the circle $\R\cup\{\infty\}$ onto $\partial S_1(\rho)$, hence a homeomorphism. The $\alpha_n(\theta)$ are pairwise distinct because the points $\xi_n(\theta)$ are, and the last assertion is Carath\'eodory's theorem.
\end{proof}

\begin{remark}\label{rem:boundary}
Theorem~\ref{thm:FS} may be regarded as a
fixed-point analogue of the Fatou--Shishikura
inequality for the present family.
Its proof is direct and uses the explicit
two-point multiplier identity established in
Lemma~\ref{lem:two}.
In particular, it treats irrationally indifferent
fixed points without requiring a general
Fatou--Shishikura inequality for transcendental
meromorphic maps.
For attracting or parabolic fixed points the theorem is contained in Lemma~\ref{lem:cycles}. The theorem holds for every $\rho\in\C^*$ in the following form: if $T_{\alpha,\rho}$ has an attracting fixed point $u$, then at most one of its other fixed points is non-repelling. Indeed, if $u\neq0$, then $e^{\rho(\alpha-1)u}={(1-u)/(1-\alpha u)}$ (see the proof of Theorem~\ref{thm:A}), and one checks that $z\mapsto(z-u)/(1-u)$ conjugates $T_{\alpha,\rho}$ to $T_{\tilde\alpha,\tilde\rho}$ with $\tilde\rho=T_{\alpha,\rho}'(u)={\rho\,(1-u)(1-\alpha u)}$ and $\tilde\alpha={\alpha(1-u)/(1-\alpha u)}$; as $\tilde\rho\in\D^*$, Theorem~\ref{thm:FS} applies to this map.
\end{remark}

\begin{remark}\label{rem:numerics}
For $\rho\in(0,1)$ we have $\xi_0(0)=\xi_*$, and $\alpha_0(0)$ is the real cusp $\alpha_*(\rho)$ of \eqref{eq:xistar}; for $\rho\in(-1,0)$, $\alpha_{-1}(1/2)$ is the parameter $\apd(\rho)$ of Theorem~\ref{thm:E}. For $\rho=1/8$ the cusps next to $\alpha_*$ on $\partial S_1$ are $\alpha_{\pm1}(0)=-0.0078708\ldots\mp0.0080960\ldots i$, and between $\alpha_*$ and these cusps lie the parameters $\alpha_0(1/2)$ and $\alpha_{-1}(1/2)$ of multiplier $-1$, equal to $-0.0142466\ldots\mp0.0121160\ldots i$, where the two largest satellite components in Figure~\ref{fig:main}(a) are attached to $S_1$.
\end{remark}

\section{Real dynamics for positive multipliers}\label{sec:positive}

For $\rho\in(0,1)$ the function $\sigma$ decreases from $1$ to $0$ on $(0,\infty)$, so there is a unique $\xi_*=\xi_*(\rho)>0$ with
\begin{equation}\label{eq:xistar}
\frac{\xi_*}{\sinh\xi_*}=\sqrt\rho,\qquad\text{and we set}\qquad \alpha_*(\rho)=A_\rho(\xi_*)=-\frac{\sqrt\rho-e^{-\xi_*}}{e^{\xi_*}-\sqrt\rho},\qquad x_*(\rho)=1-\frac{e^{\xi_*}}{\sqrt\rho}.
\end{equation}

In Lemmas~\ref{lem:realmaps}, \ref{lem:monotone} and~\ref{prop:realfixed} we assume that $\rho\in(0,1)$ and that $\alpha$ is real. Then $T_\alpha$ maps $\R$ into $\R\cup\{\infty\}$.

\begin{lemma}\label{lem:realmaps}
Let $\alpha\in\R\setminus\{0,1\}$.
\begin{enumerate}\itemgap
\item[(a)] If $\alpha<0$, then $T_\alpha$ has no real pole and restricts to an increasing real-analytic diffeomorphism of $\R$ onto $(1/\alpha,1)$.
\item[(b)] If $0<\alpha<1$, then $T_\alpha$ has exactly one real pole, $p_\alpha=\log\alpha/(\rho(1-\alpha))<0$, and $T_\alpha$ is increasing on $(p_\alpha,\infty)$ with $T_\alpha((0,\infty))=(0,1)$.
\end{enumerate}
\end{lemma}

\begin{proof}
For real $x$ put $w=e^{\rho(\alpha-1)x}>0$. In both cases $\alpha<1$, so that $\rho(\alpha-1)<0$ and $x\mapsto w$ is a decreasing real-analytic diffeomorphism of $\R$ onto $(0,\infty)$; thus $w\to+\infty$ as $x\to-\infty$, and $w\to0$ as $x\to+\infty$. The real poles of $T_\alpha$ are the real solutions of $\alpha w=1$, and by \eqref{eq:derivative},
\[
T_\alpha'(x)=\frac{\rho(\alpha-1)^2\,w}{(\alpha w-1)^2}>0
\]
at every real point $x$ which is not a pole.\gap

(a) Let $\alpha<0$. Then $\alpha w-1<-1$ for all real $x$, so that $T_\alpha$ has no real pole, and $T_\alpha$ is real-analytic and strictly increasing on $\R$, with positive derivative. Moreover, $T_\alpha(x)={(w-1)/(\alpha w-1)}$ tends to $1/\alpha$ as $x\to-\infty$, where $w\to+\infty$, and to $1$ as $x\to+\infty$, where $w\to0$. By the intermediate value theorem, $T_\alpha(\R)=(1/\alpha,1)$, and $T_\alpha$ is an increasing real-analytic diffeomorphism of $\R$ onto $(1/\alpha,1)$.\gap

(b) Let $0<\alpha<1$. Then $\alpha w=1$ if and only if $\rho(\alpha-1)x=-\log\alpha$, that is, if and only if $x=p_\alpha=\log\alpha/(\rho(1-\alpha))$, and $p_\alpha<0$ because $\log\alpha<0$. Thus $p_\alpha$ is the only real pole of $T_\alpha$, and $T_\alpha$ is increasing on $(p_\alpha,\infty)$. Since $0\in(p_\alpha,\infty)$, $T_\alpha(0)=0$ and $T_\alpha(x)\to1$ as $x\to+\infty$, we obtain $T_\alpha((0,\infty))=(0,1)$.
\end{proof}

\begin{lemma}\label{lem:monotone}
On $(0,\infty)$:
\begin{enumerate}\itemgap
\item[(a)] $\sigma$ decreases strictly from $1$ to $0$; $a$ decreases strictly from $1/\rho$ to $0$; $b$ increases strictly from $1/\rho$ to $+\infty$; and $m_\rho=\sigma^2/\rho$ decreases strictly from $1/\rho$ to $0$.
\item[(b)] There are unique points $0<\xi_0<\xi_*$ with $a(\xi_0)=1$ and $m_\rho(\xi_*)=1$.
\item[(c)] $A_\rho$ decreases strictly on $(0,\xi_*]$ from $1$ to $\alpha_*=A_\rho(\xi_*)$, and increases strictly on $[\xi_*,\infty)$ from $\alpha_*$ to $0$. Moreover $A_\rho(\xi_0)=0$, $A_\rho>0$ on $(0,\xi_0)$, and $-1<\alpha_*\le A_\rho<0$ on $(\xi_0,\infty)$.
\end{enumerate}
\end{lemma}

\begin{proof}
(a) The function $\sinh\xi/\xi=\sum_{k\ge0}\xi^{2k}/(2k+1)!$ increases strictly from $1$ to $+\infty$ on $(0,\infty)$. Hence $\sigma$ decreases strictly from $1$ to $0$, and $m_\rho=\sigma^2/\rho$ decreases strictly from $1/\rho$ to $0$. By \eqref{eq:ab},
\[
a(\xi)=\frac{1}{\rho\,\varphi(2\xi)}\qquad\text{and}\qquad b(\xi)=\frac{\psi(2\xi)}{\rho},\qquad\text{where}\quad\varphi(t)=\frac{e^t-1}{t},\quad\psi(t)=\frac{t}{1-e^{-t}}.
\]
The function $\varphi(t)=\sum_{k\ge0}t^k/(k+1)!$ increases strictly from $1$ to $+\infty$ on $(0,\infty)$, so that $a$ decreases strictly from $1/\rho$ to $0$. The derivative of $\psi$ has the sign of $1-e^{-t}-te^{-t}$, which is positive for $t>0$ because $e^t>1+t$; moreover, $\psi(t)\to1$ as $t\to0^+$ and $\psi(t)\to+\infty$ as $t\to+\infty$. Hence $b$ increases strictly from $1/\rho$ to $+\infty$. In particular $b>1/\rho>1$ on $(0,\infty)$.\gap

(b) By (a), the continuous functions $a$ and $m_\rho$ decrease strictly from $1/\rho>1$ to $0$ on $(0,\infty)$. Hence there are unique points $\xi_0>0$ and $\xi_*>0$ with $a(\xi_0)=1$ and $m_\rho(\xi_*)=1$. Moreover
\[
\red{m_\rho(\xi_0)=\rho\,a(\xi_0)\,b(\xi_0)=\rho\,b(\xi_0)>1=m_\rho(\xi_*),}
\]
and since $m_\rho$ is decreasing, we get $\xi_0<\xi_*$.\gap

(c) By (a), $b>1$ on $(0,\infty)$, so that $(0,\infty)\subset E_\rho$ and $A_\rho=(1-a)/(1-b)$ is real-analytic on $(0,\infty)$. By \eqref{eq:Aprime}, $A_\rho'$ has the sign of $1-m_\rho$, which is negative on $(0,\xi_*)$ and positive on $(\xi_*,\infty)$ by (a) and (b). Hence $A_\rho$ decreases strictly on $(0,\xi_*]$ and increases strictly on $[\xi_*,\infty)$. As $\xi\to0^+$, $a$ and $b$ tend to $1/\rho\neq1$, so $A_\rho=(1-a)/(1-b)\to1$; as $\xi\to+\infty$, $a\to0$ and $b\to+\infty$, so $A_\rho\to0$. This proves the first assertion; in particular, $\alpha_*=A_\rho(\xi_*)$ is the minimum of $A_\rho$ on $(0,\infty)$, and $\alpha_*<0$. Since $b>1$, the sign of $A_\rho=(a-1)/(b-1)$ is the sign of $a-1$, which is positive on $(0,\xi_0)$, zero at $\xi_0$ and negative on $(\xi_0,\infty)$. Finally, $a+b=2\xi\coth\xi/\rho>2$, because $\xi\coth\xi>1$ and $\rho<1$. Hence $1-a<b-1$ and $A_\rho>-1$ on $(0,\infty)$; in particular, $\alpha_*>-1$.
\end{proof}

Since $\sigma(\xi_*)=\sqrt\rho$, formula \eqref{eq:Au} gives the expressions for $\alpha_*$ and $x_*=u_\rho(\xi_*)$ in \eqref{eq:xistar}.

\begin{lemma}[Real fixed-point branches]\label{prop:realfixed}

Let $\alpha\in\R\setminus\{1\}$. The nonzero real fixed points of $T_\alpha$ are the points $u_\rho(\xi)$ with $\xi\in\R\setminus\{0,-\xi_0\}$ and $A_\rho(\xi)=\alpha$. Consequently:
\begin{enumerate}\itemgap
\item[(a)] if $\alpha_*<\alpha<0$, there are exactly two of them, $x_1=u_\rho(\xi_1)<x_2=u_\rho(\xi_2)<0$, where $\xi_0<\xi_2<\xi_*<\xi_1$ are the two solutions of $A_\rho(\xi)=\alpha$ in $(0,\infty)$;
\item[(b)] if $\alpha=\alpha_*$, there is exactly one, $x_*=u_\rho(\xi_*)<0$, and its multiplier is $1$;
\item[(c)] if $1/\alpha_*<\alpha<\alpha_*$, there is none;
\item[(d)] if $\alpha\le1/\alpha_*$, there are one or two, and they lie in $(0,1)$;
\item[(e)] if $0\le\alpha<1$ or $\alpha>1$, there is exactly one; it is negative and repelling.
\end{enumerate}
\end{lemma}

\begin{proof}
If $\alpha$ and $u$ are real, so is $\xi=\rho(\alpha-1)u/2$; conversely $A_\rho$ and $u_\rho$ are real on the real axis. By Lemma~\ref{lem:monotone}(a), $b>1$ on $(0,\infty)$, and $b(\xi)=a(-\xi)$ equals $1$ on $(-\infty,0)$ only at $-\xi_0$. Hence $E_\rho\cap\R=\R\setminus\{0,-\xi_0\}$, and the first assertion follows from Theorem~\ref{thm:A}. It remains to count the solutions of $A_\rho(\xi)=\alpha$ in $\R\setminus\{0,-\xi_0\}$ and to locate the corresponding fixed points. By Lemma~\ref{lem:monotone}(c) and the relation $A_\rho(-\xi)=1/A_\rho(\xi)$, the function $A_\rho$ maps $(0,\xi_0]$ bijectively onto $[0,1)$, each of $(\xi_0,\xi_*]$ and $[\xi_*,\infty)$ bijectively onto $[\alpha_*,0)$, the interval $(-\xi_0,0)$ bijectively onto $(1,\infty)$, and each of $[-\xi_*,-\xi_0)$ and $(-\infty,-\xi_*]$ bijectively onto $(-\infty,1/\alpha_*]$. Recall that $1/\alpha_*<-1<\alpha_*<0$. Moreover, for $\xi>0$, the point $u_\rho(\xi)=1-b(\xi)$ is negative and strictly decreasing in $\xi$ by Lemma~\ref{lem:monotone}(a), and for $\xi<0$ we have $u_\rho(\xi)=1-a(-\xi)$ and $m_\rho(\xi)=m_\rho(-\xi)$.\gap

(a) Let $\alpha_*<\alpha<0$. Then the equation $A_\rho(\xi)=\alpha$ has exactly two solutions, $\xi_2\in(\xi_0,\xi_*)$ and $\xi_1\in(\xi_*,\infty)$. Since $u_\rho$ is negative and strictly decreasing on $(0,\infty)$, the two fixed points satisfy $x_1=u_\rho(\xi_1)<x_2=u_\rho(\xi_2)<0$.\gap

(b) Let $\alpha=\alpha_*$. Then $\xi_*$ is the only solution, the fixed point is $x_*=u_\rho(\xi_*)<0$, and its multiplier is $m_\rho(\xi_*)=1$.\gap

(c) Let $1/\alpha_*<\alpha<\alpha_*$. Then $\alpha$ belongs to none of the sets $[0,1)$, $[\alpha_*,0)$, $(1,\infty)$ and $(-\infty,1/\alpha_*]$, so that there is no solution.\gap

(d) Let $\alpha\le1/\alpha_*$. Then there is one solution in each of the intervals $[-\xi_*,-\xi_0)$ and $(-\infty,-\xi_*]$, and these two solutions coincide if and only if $\alpha=1/\alpha_*$. For each solution $\xi$ we have $-\xi>\xi_0$, hence $0<a(-\xi)<1$ and $u_\rho(\xi)=1-a(-\xi)\in(0,1)$.\gap

(e) Let $0\le\alpha<1$. Then there is exactly one solution $\xi$, and $\xi\in(0,\xi_0]$. The fixed point $u_\rho(\xi)$ is negative, and its multiplier is $m_\rho(\xi)\ge m_\rho(\xi_0)>1$ by Lemma~\ref{lem:monotone}. Let $\alpha>1$. Then there is exactly one solution $\xi$, and $\xi\in(-\xi_0,0)$. Since $0<-\xi<\xi_0$, we have $a(-\xi)>1$, so that $u_\rho(\xi)=1-a(-\xi)<0$, and $m_\rho(\xi)=m_\rho(-\xi)>m_\rho(\xi_0)>1$. In both cases the fixed point is negative and repelling.
\end{proof}

We now examine how the global geometry obtained
above is reflected in the real parameter line.
For positive multipliers, the order-preserving
character of the real maps on the relevant parameter
interval imposes strong restrictions on their
dynamics. We show that these restrictions determine
the entire real slice and identify its nonzero
endpoint with a cusp of the main shell component.

\begin{theorem}\label{thm:C}
Let $\rho\in(0,1)$. Then $-1<\alpha_*(\rho)<0$, and for $\alpha\in\R\setminus\{0,1\}$ the orbit of the asymptotic value $1/\alpha$ under $T_{\alpha,\rho}$ converges to $0$ if and only if $\alpha\notin[\alpha_*(\rho),0)$. In other words
\[
\T_\rho\cap\R=[\alpha_*(\rho),0)\qquad\text{and}\qquad S_1(\rho)\cap\R=(\alpha_*(\rho),0).
\]
For $\alpha=\alpha_*(\rho)$ the map $T_{\alpha,\rho}$ has a parabolic fixed point $x_*(\rho)<0$ of multiplier $1$, which attracts $1/\alpha$.
\end{theorem}

\begin{proof}[Proof of Theorem~\ref{thm:C}]
The inequality $-1<\alpha_*<0$ is part of Lemma~\ref{lem:monotone}(c).\gap

\emph{Case $\alpha<0$.} By Lemma~\ref{lem:realmaps}(a), the sequence $y_n=T_\alpha^n(1/\alpha)$ is well defined, $y_1=T_\alpha(1/\alpha)>1/\alpha=y_0$, and since $T_\alpha$ is increasing, $(y_n)$ is increasing and bounded above by $1$. Its limit $q$ is a fixed point of $T_\alpha$. If $q'$ is any real fixed point, then $q'\in T_\alpha(\R)=(1/\alpha,1)$, so $y_0<q'$ and inductively $y_n<q'$ for all $n$; thus $q\le q'$. Hence $q$ is the smallest real fixed point of $T_\alpha$, and $y_n\to0$ if and only if $T_\alpha$ has no negative fixed point. By Lemma~\ref{prop:realfixed}, this happens if and only if $\alpha\notin[\alpha_*,0)$. For $\alpha\in(\alpha_*,0)$ the limit is $q=x_1$, which is attracting because its multiplier is $m_\rho(\xi_1)\in(0,1)$; hence $\alpha\in S_1(\rho)$. For $\alpha=\alpha_*$ the limit is the parabolic fixed point $x_*$, so $\alpha_*\in\T_\rho\setminus S_1(\rho)$.\gap

\emph{Case $0<\alpha<1$.} Here $1/\alpha>1$, and by Lemma~\ref{lem:realmaps}(b), $T_\alpha$ maps $(0,\infty)$ increasingly into $(0,1)$. By Lemma~\ref{prop:realfixed}(e), $T_\alpha$ has no positive fixed point, and $T_\alpha(x)<x$ for small $x>0$ because $T_\alpha'(0)=\rho<1$; hence $T_\alpha(x)<x$ for all $x>0$. Therefore every orbit in $(0,\infty)$ decreases to the fixed point $0$; in particular $T_\alpha^n(1/\alpha)\to0$.\gap

\emph{Case $\alpha>1$.} By Lemma~\ref{lem:basic}(c), $T_\alpha^n(1/\alpha)=\alpha^{-1}T_{1/\alpha}^n(1)$, and $1/\alpha\in(0,1)$. By the previous case applied to the parameter $1/\alpha$, the orbit of the point $1\in(0,\infty)$ under $T_{1/\alpha}$ converges to $0$.\gap

Altogether, for $\alpha\in\R\setminus\{0,1\}$ we have $\alpha\in\T_\rho$ if and only if $\alpha\in[\alpha_*,0)$. Finally $S_1(\rho)\cap\R\subset\T_\rho\cap\R$, and we have seen that $(\alpha_*,0)\subset S_1(\rho)$ and $\alpha_*\notin S_1(\rho)$.
\end{proof}

\begin{remark}\label{rem:realslice}
For the Tandelbrot set of \cite{ABF}, which contains the parameter $\alpha=0$ by convention (Remark~\ref{rem:ABF}), Theorem~\ref{thm:C} reads
\[
\T\cap\R=[\alpha_*,0],
\]
where $\alpha_*=\alpha_*(1/8)=-0.018977183955\ldots$ and $\xi_*=2.747771727378\ldots$ The point $\alpha_*$ is the cusp of the main component visible in \cite[Figure~3]{ABF}, and the existence of a cusp on the real axis was observed, for $\rho=2/3$, in \cite[Section~4]{CJK23}.
\end{remark}

Theorem~\ref{thm:C} only describes the orbit of the asymptotic value $1/\alpha$. To see how the real slice lies in the main shell component, and why, unlike the real slice $[-2,1/4]$ of the Mandelbrot set, it contains no bifurcation parameter besides its endpoint $\alpha_*(\rho)$, we also need the dynamics of $T_{\alpha,\rho}$ on the whole real axis and the multiplier of the attracting fixed point along the slice. This is the purpose of the next theorem.

\begin{theorem}\label{thm:D}
Let $\rho\in(0,1)$ and $\alpha_*=\alpha_*(\rho)$.
\begin{enumerate}\itemgap
\item[(a)] For every $\alpha<0$ the map $T_{\alpha,\rho}$ restricts to an increasing real-analytic diffeomorphism of $\R$ onto $(1/\alpha,1)$; in particular every real orbit is monotone and converges to a real fixed point.
\item[(b)] If $\alpha_*<\alpha<0$, then $T_{\alpha,\rho}$ has exactly three real fixed points $x_1<x_2<0$, with multipliers $0<T_\alpha'(x_1)<1<T_\alpha'(x_2)<1/\rho$. The real points attracted to $x_1$ are those of $(-\infty,x_2)$, the real points attracted to $0$ are those of $(x_2,\infty)$, and $1/\alpha<x_1$.
\item[(c)] The multiplier $\nu(\alpha)=T_\alpha'(x_1(\alpha))$ is a decreasing real-analytic diffeomorphism of $(\alpha_*,0)$ onto $(0,1)$, with $\nu(\alpha)\to1$ as $\alpha\to\alpha_*$ and
\[
\nu(\alpha)=\frac{\rho\,e^{-\rho}}{\alpha^2}\,e^{-\rho/|\alpha|}\,\bigl(1+O(|\alpha|)\bigr)\qquad\text{as }\alpha\to0^-.
\]
\end{enumerate}
\end{theorem}

\begin{proof}[Proof of Theorem~\ref{thm:D}]
(a) is Lemma~\ref{lem:realmaps}(a): an orbit of an increasing continuous self-map of $\R$ with bounded image is monotone and bounded, and its limit is a fixed point.\gap

(b) Let $\alpha_*<\alpha<0$. By Lemma~\ref{prop:realfixed}(a), the real fixed points are $x_1<x_2<0$, with multipliers $m_\rho(\xi_1)\in(0,1)$ and $m_\rho(\xi_2)\in(1,m_\rho(\xi_0))\subset(1,1/\rho)$ by Lemma~\ref{lem:monotone}. The function $h(x)=T_\alpha(x)-x$ has constant sign on each of the intervals $(-\infty,x_1)$, $(x_1,x_2)$, $(x_2,0)$ and $(0,\infty)$. It is positive on $(-\infty,x_1)$, because $T_\alpha(x)>1/\alpha>x$ for $x<1/\alpha$; negative on $(x_1,x_2)$, because $h'(x_1)=T_\alpha'(x_1)-1<0$; positive on $(x_2,0)$ and negative on $(0,\infty)$, because $h'(0)=\rho-1<0$. Since orbits are monotone, the assertions on the basins follow. Also $1/\alpha<x_1$ because $x_1\in T_\alpha(\R)$.\gap

(c) By Lemma~\ref{lem:monotone} and \eqref{eq:Aprime}, $A_\rho$ is an increasing real-analytic diffeomorphism of $(\xi_*,\infty)$ onto $(\alpha_*,0)$, and $m_\rho$, with $m_\rho'=2\sigma\sigma'/\rho<0$, is a decreasing one of $(\xi_*,\infty)$ onto $(0,1)$. Since $\nu(A_\rho(\xi))=m_\rho(\xi)$ for $\xi>\xi_*$, the first assertion follows. For the asymptotics let $\alpha=A_\rho(\xi)\to0^-$, that is, $\xi\to+\infty$. From $\alpha=-(1-a)/(b-1)$ we get $b=1+(1-a)/|\alpha|$, and by \eqref{eq:ab}, $a=O(\xi e^{-2\xi})$ and $2\xi=\rho\,b\,(1-e^{-2\xi})$. Since $1/|\alpha|=O(\xi)$, this yields $2\xi=\rho+\rho/|\alpha|+O(\xi^2e^{-2\xi})$. Hence
\[
e^{-2\xi}=e^{-\rho}e^{-\rho/|\alpha|}\bigl(1+o(|\alpha|)\bigr)\qquad\text{and}\qquad4\xi^2=\rho^2\alpha^{-2}(1+|\alpha|)^2\bigl(1+o(|\alpha|)\bigr),
\]
and therefore
\[
\nu(\alpha)=\frac{\sigma(\xi)^2}{\rho}=\frac{4\xi^2e^{-2\xi}}{\rho\,(1-e^{-2\xi})^2}=\frac{\rho\,e^{-\rho}}{\alpha^2}\,e^{-\rho/|\alpha|}\bigl(1+O(|\alpha|)\bigr).\qedhere
\]
\end{proof}

Thus $S_1(\rho)\cap\mathbb R=(\alpha_*(\rho),0)$
is the internal ray of argument zero.
Its closure in the parameter plane joins the
parabolic cusp $\alpha_*(\rho)$ to the virtual
centre $0$ (in the sense of \cite{FK21}), at which the multiplier vanishes to infinite order; it meets no component of period greater than one, because the real maps are monotone.

\begin{corollary}\label{cor:rho}
The function $\rho\mapsto\alpha_*(\rho)$ is a decreasing real-analytic diffeomorphism of $(0,1)$ onto $(-1,0)$. With $t=2\xi_*(\rho)\in(0,\infty)$ and $G(t)=e^t-t-1$ it is given parametrically by $\rho=t^2/(2(\cosh t-1))$ and $\alpha_*=-G(-t)/G(t)$.
\end{corollary}

\begin{proof}[Proof of Corollary~\ref{cor:rho}]
We have $\rho=\sigma(\xi_*)^2$, and inserting $\sqrt\rho=2\xi_*/(e^{\xi_*}-e^{-\xi_*})$ into \eqref{eq:xistar} gives the formula for $\alpha_*$. By Lemma~\ref{lem:monotone}(a), $t\mapsto\rho$ is a decreasing diffeomorphism of $(0,\infty)$ onto $(0,1)$. The derivative of $G(-t)/G(t)$ is $(1-e^{-t})\,g(t)/G(t)^2$, where $g(t)=(2-t)e^t-(2+t)$ is negative on $(0,\infty)$ since $g(0)=g'(0)=0$ and $g''(t)=-te^t<0$. Hence $t\mapsto\alpha_*$ increases from $-1$ to $0$, with nonvanishing derivative.
\end{proof}

For instance, $\alpha_*(2/3)=-0.2172547\ldots$, which in the coordinate \eqref{eq:CJKcoordinate} is $\lambda=1.867630\ldots$, the real cusp of the unbounded period one component in \cite[Figure~2]{CJK23}.\gap

\begin{figure}[t]
\centering
\includegraphics[width=\textwidth]{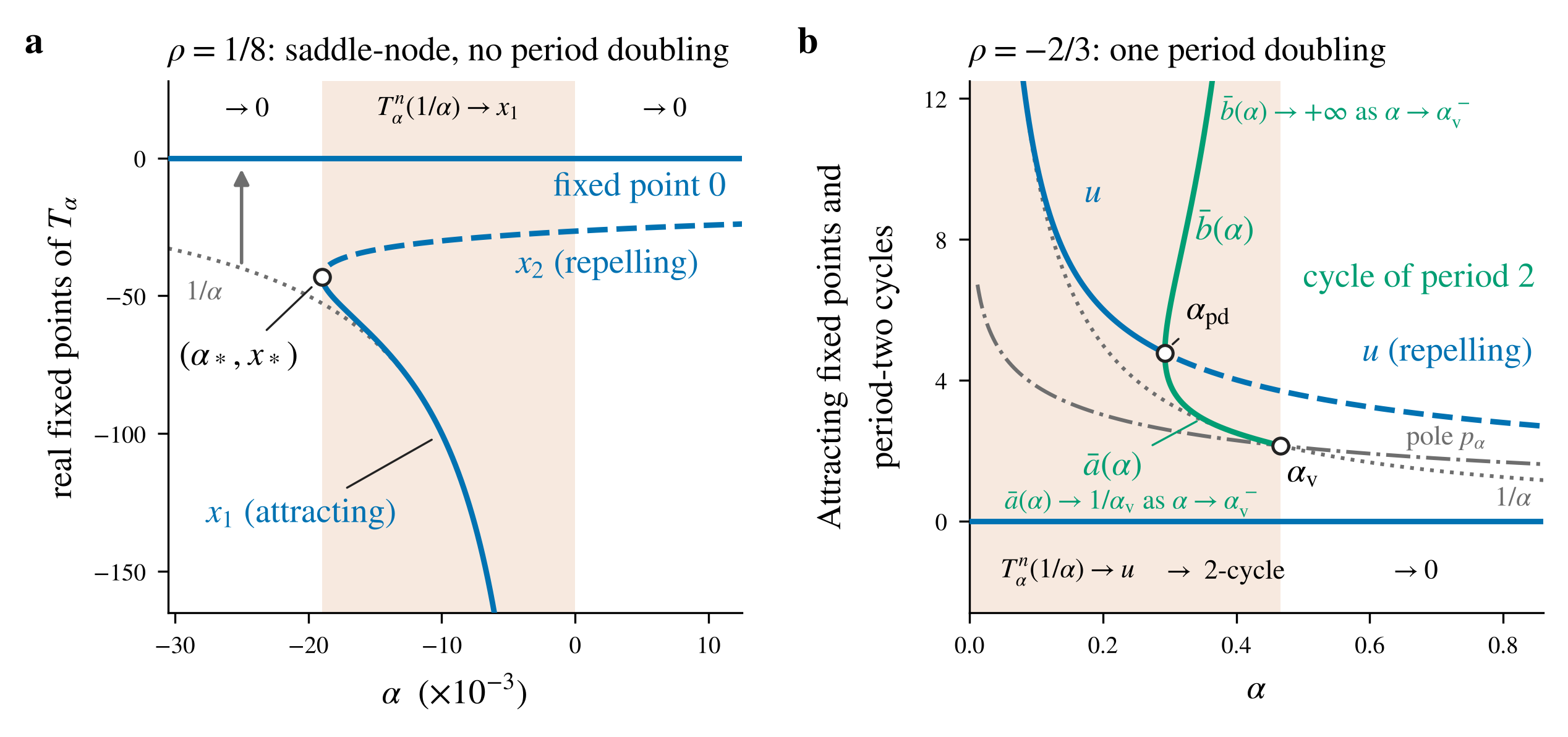}
\caption{Real slices (shaded). (a) $\rho=1/8$: the real fixed points of $T_\alpha$ (Lemma~\ref{prop:realfixed}); the attracting branch $x_1(\alpha)$ and the repelling branch $x_2(\alpha)$ (dashed) meet at the saddle-node $(\alpha_*,x_*)=(-0.018977\ldots,-43.1455\ldots)$, and the orbit of $1/\alpha$ (dotted) increases to the lowest fixed point above it, which is $0$ for $\alpha<\alpha_*$ (arrow). (b) $\rho=-2/3$: the fixed points and the cycle of period two to which the orbit of $1/\alpha$ converges (Theorem~\ref{thm:E}): the nonzero real fixed point $u$ for $\alpha\le\apd=0.29281\ldots$, then an attracting cycle $\{\bar a(\alpha),\bar b(\alpha)\}$ of period two, with $\bar a(\alpha)\to1/\av$ and $\bar b(\alpha)\to+\infty$ as $\alpha\to\av^-$, where $\av=0.46641\ldots$ and $1/\alpha$ (dotted) meets the real pole $p_\alpha$ of $T_\alpha$ (dash-dotted); for $\alpha>\av$ the orbit converges to $0$. The dashed curve is the fixed point $u$ after it has become repelling.}
\label{fig:real}
\end{figure}

\section{Real dynamics for negative multipliers}\label{sec:negative}

For negative multipliers the picture is different, and we describe it completely. Let $W_{-1}:[-1/e,0)\to(-\infty,-1]$ be the lower real branch of the Lambert function, that is, the inverse of $x\mapsto xe^x$ on $(-\infty,-1]$; see \cite{CGHJK}.

Let $\rho\in(-1,0)$ and let $\alpha$ be real. Then $T_\alpha'<0$ on the real axis, so that real orbits are no longer monotone; but the real maps have negative Schwarzian derivative
\[
\red{SF=\frac{F'''}{F'}-\frac{3}{2}\Bigl(\frac{F''}{F'}\Bigr)^{2}.}
\]
We use the following consequences, which go back to Singer \cite{Si78}.

\begin{lemma}[Consequences of the negative Schwarzian derivative]\label{lem:schwarz}

Let $J\subset\R$ be an open interval and let $F:J\to\R$ be of class $C^3$ with $F'>0$ and $SF<0$ on $J$.
\begin{enumerate}\itemgap
\item[(a)] $F'$ has no local minimum in $J$.
\item[(b)] If $p_1<p_2<p_3$ are fixed points of $F$ in $J$, then $F'(p_2)>1$.
\item[(c)] If $p<q$ are fixed points of $F$ in $J$ and $F'(q)>1$, then $F'(p)\neq1$.
\end{enumerate}
\end{lemma}

\begin{proof}
(a) Suppose that $F'$ has a local minimum at a point $x_0\in J$. Since $F'$ is of class $C^2$, we have $F''(x_0)=0$ and $F'''(x_0)\ge0$, and therefore
\[
SF(x_0)=\frac{F'''(x_0)}{F'(x_0)}-\frac32\Bigl(\frac{F''(x_0)}{F'(x_0)}\Bigr)^2=\frac{F'''(x_0)}{F'(x_0)}\ge0,
\]
which contradicts the hypothesis $SF<0$.\gap

(b) By the mean value theorem, applied to $F$ on $[p_1,p_2]$ and on $[p_2,p_3]$, there are $c_1\in(p_1,p_2)$ and $c_2\in(p_2,p_3)$ with $F'(c_1)=F'(c_2)=1$. Suppose that $F'(p_2)\le1$. Then the minimum of the continuous function $F'$ on the compact interval $[c_1,c_2]$ is at most $F'(p_2)\le1=F'(c_1)=F'(c_2)$. Hence it is attained at a point of the open interval $(c_1,c_2)$: at $p_2$ if it is equal to $1$, and at no endpoint if it is smaller than $1$. This point is a local minimum of $F'$ in $J$, contradicting (a).\gap

(c) Suppose that $F'(p)=1$, and choose $c\in(p,q)$ with $F'(c)=1$ by the mean value theorem. As in (b), if $F'$ took a value smaller than $1$ on $[p,c]$, then its minimum on $[p,c]$ would be attained at an interior point, contradicting (a). Hence $F'\ge1$ on $[p,c]$. Moreover, $F'\not\equiv1$ there, because otherwise $F''=F'''=0$ and $SF=0$ on $(p,c)$. Since $F(p)=p$, it follows that
\[
F(c)-c=\int_p^c\bigl(F'(x)-1\bigr)\,dx>0.
\]
On the other hand, $F(q)=q$ and $F'(q)>1$, so that $F(x)<x$ for $x<q$ close to $q$. By the intermediate value theorem, $F(x)-x$ has a zero in $(c,q)$. Let $p'$ be the smallest zero of $F(x)-x$ in $(c,q)$. Then $F(x)>x$ on $(c,p')$ and $F(p')=p'$, so that
\[
F'(p')=\lim_{x\to p'^{-}}\frac{F(x)-p'}{x-p'}\le1,
\]
which contradicts (b) for the fixed points $p<p'<q$.
\end{proof}

In Lemma~\ref{lem:negreal}(d), $\xi_*>0$ denotes the unique solution of $\xi_*/\sinh\xi_*=\sqrt{|\rho|}$, and $\apd(\rho)=A_\rho(\xi_*)$, as in Theorem~\ref{thm:E} below.

\begin{lemma}\label{lem:negreal}
Let $\rho\in(-1,0)$, $r=|\rho|$ and $\alpha\in\R\setminus\{0,1\}$.
\begin{enumerate}\itemgap
\item[(a)] $T_\alpha'<0$ at every real point which is not a pole, and $ST_\alpha=-\rho^2(\alpha-1)^2/2$. Hence $F=T_\alpha^2$ satisfies $F'>0$ and $SF<0$ on every open interval $J$ such that neither $J$ nor $T_\alpha(J)$ contains a pole.
\item[(b)] If $\alpha<0$, then $T_\alpha$ is a decreasing diffeomorphism of $\R$ onto $(1/\alpha,1)$.
\item[(c)] If $0<\alpha<1$, then $T_\alpha$ has exactly one real pole, $p_\alpha=\log(1/\alpha)/(r(1-\alpha))>1/r$. It maps $I_L=(-\infty,p_\alpha)$ decreasingly onto $(-\infty,1)\subset I_L$, and $I_R=(p_\alpha,\infty)$ decreasingly onto $(1/\alpha,\infty)$. Its real fixed points are $0\in I_L$ and one point $u=u(\alpha)\in I_R$, and $u>1/\alpha$.
\item[(d)] $A_\rho$ is a decreasing diffeomorphism of $(0,\infty)$ onto $(0,1)$. If $\alpha=A_\rho(\xi)$ with $\xi>0$, then $u(\alpha)=u_\rho(\xi)$ and $T_\alpha'(u(\alpha))=-\sigma(\xi)^2/r$. Thus $\alpha\mapsto T'_\alpha(u(\alpha))$ is a decreasing real-analytic diffeomorphism of $(0,1)$ onto $(-1/r,0)$, which takes the value $-1$ at $\apd(\rho)=A_\rho(\xi_*)$.
\item[(e)] If $\alpha<0$, all real orbits of $T_\alpha$ converge to $0$. If $0<\alpha<1$, all orbits starting in $I_L$ converge to $0$; in particular the asymptotic value $1$ is attracted to $0$.
\item[(f)] There is a unique $\av\in(0,1)$ with $\av\log(1/\av)=r(1-\av)$; it satisfies $\av<r$ and $\av=\rho/W_{-1}(\rho e^\rho)$. For $0<\alpha<1$ we have $1/\alpha\in I_R$ if $\alpha<\av$, $1/\alpha=p_\alpha$ if $\alpha=\av$, and $1/\alpha\in I_L$ if $\alpha>\av$.
\end{enumerate}
\end{lemma}

\begin{proof}
(a) The first claim is \eqref{eq:derivative}. By Lemma~\ref{lem:basic}(a), $T_\alpha$ is the composition of $x\mapsto e^{cx}$, $c=\rho(\alpha-1)$, whose Schwarzian derivative is $-c^2/2$, with a M\"obius transformation, which does not change the Schwarzian derivative. The assertion on $F$ follows from the chain rule $S(f\circ g)=(Sf\circ g)\,(g')^2+Sg$.\gap

(b), (c) For $\alpha<1$ the function
\[
w=e^{\rho(\alpha-1)x}=e^{r(1-\alpha)x}
\]
increases from $0$ to $+\infty$ on $\R$. If $\alpha<0$, then $\alpha w-1<0$, and $T_\alpha(x)\to1$ as $x\to-\infty$ and $T_\alpha(x)\to1/\alpha$ as $x\to+\infty$. If $0<\alpha<1$, then $\alpha w=1$ exactly at $x=p_\alpha$, and $p_\alpha>1/r$ because $\log(1/\alpha)>1-\alpha$; moreover $T_\alpha(x)\to1$ as $x\to-\infty$, $T_\alpha(x)\to\mp\infty$ as $x\to p_\alpha^{\mp}$, and $T_\alpha(x)\to1/\alpha$ as $x\to+\infty$. On each of $I_L$ and $I_R$ the function $x-T_\alpha(x)$ increases from $-\infty$ to $+\infty$, so there is exactly one fixed point in each; the one in $I_R$ lies in $T_\alpha(I_R)=(1/\alpha,\infty)$.\gap

(d) For $\xi>0$, \eqref{eq:ab} and $\rho<0$ give $b(\xi)<a(\xi)<0$ and $m_\rho(\xi)=-\sigma(\xi)^2/r<0$. Hence $0<A_\rho<1$, and $A_\rho'<0$ by \eqref{eq:Aprime}; moreover $A_\rho\to1$ as $\xi\to0^+$, where $a,b\to1/\rho$, and $A_\rho\to0$ as $\xi\to+\infty$, where $a\to0$ and $b\to-\infty$. If $0<\alpha<1$, then $\xi:=\rho(\alpha-1)u(\alpha)/2>0$, and Theorem~\ref{thm:A} gives $\alpha=A_\rho(\xi)$, $u(\alpha)=u_\rho(\xi)$ and $T_\alpha'(u(\alpha))=m_\rho(\xi)$. The last assertion holds because $\sigma$ decreases from $1$ to $0$ on $(0,\infty)$, with $\sigma'<0$, and $\sigma(\xi_*)^2=r$.\gap

(e) Let $J=\R$ and $K=[1/\alpha,1]$ if $\alpha<0$, and let $J=I_L$ and $K=[T_\alpha(1),1]$ if $0<\alpha<1$. By (b) and (c), $T_\alpha(J)\subset J$, $T_\alpha^2(J)\subset K\subset J$ and $T_\alpha(K)\subset K$, and $0$ is the only fixed point of the decreasing map $T_\alpha|_J$. By (a), $F=T_\alpha^2$ is increasing on $J$, so for $x\in K$ the sequence $(F^n(x))$ is monotone and converges to a fixed point of $F$ in $K$. If $F$ had a fixed point $q\neq0$ in $J$, then $T_\alpha(q)\neq q$ would be another one, and $q$ and $T_\alpha(q)$ would have opposite signs because $T_\alpha$ is decreasing and $T_\alpha(0)=0$. Lemma~\ref{lem:schwarz}(b) would then give $F'(0)>1$, whereas $F'(0)=\rho^2<1$. Hence $F^n(x)\to0$ for all $x\in K$, and therefore $T_\alpha^n(x)\to0$ for all $x\in J$.\gap

(f) Let $g(\alpha)=\alpha\log(1/\alpha)/(1-\alpha)$. By (c), $1/\alpha>p_\alpha$ if and only if $g(\alpha)<r$. Now
\[
g'(\alpha)=\frac{\alpha-1-\log\alpha}{(1-\alpha)^2}>0,\qquad g(0^+)=0\qquad\text{and}\qquad g(1^-)=1,
\]
which gives the existence and uniqueness of $\av$ and the trichotomy, and $g(\alpha)>\alpha$ gives $\av<r$. Finally, $1/\alpha=p_\alpha$ means that $\alpha e^{\rho(\alpha-1)/\alpha}=1$, that is, $We^{W}=\rho e^{\rho}$ for $W=\rho/\alpha$. As $xe^x$ decreases on $(-\infty,-1]$ and increases on $[-1,\infty)$, the only real solutions are $W=\rho$, which corresponds to $\alpha=1$, and $W=W_{-1}(\rho e^\rho)$.
\end{proof}

The situation changes substantially when the
distinguished multiplier is negative.
The real map reverses orientation on each interval
of continuity, and the preceding monotonicity
argument no longer excludes periodic orbits of
period two.

We show that the resulting bifurcation structure
is nevertheless completely determined.
Exactly one period-doubling bifurcation occurs
along the real slice, and the attracting cycle
created at this bifurcation persists up to a
virtual centre.
The location of this virtual centre can be expressed
explicitly through the lower real branch of the
Lambert $W$-function.

\begin{theorem}\label{thm:E}
Let $\rho\in(-1,0)$, let $\xi_*>0$ be the solution of $\xi_*/\sinh\xi_*=\sqrt{|\rho|}$, and put
\[
\apd(\rho)=A_\rho(\xi_*)=\frac{\sqrt{|\rho|}+e^{-\xi_*}}{\sqrt{|\rho|}+e^{\xi_*}},\qquad \av(\rho)=\frac{\rho}{W_{-1}(\rho e^{\rho})}.
\]
Then $0<\apd(\rho)<\av(\rho)<|\rho|$, and for $\alpha\in\R\setminus\{0,1\}$ the following holds.
\begin{enumerate}\itemgap
\item[(a)] If $0<\alpha<\apd(\rho)$, the orbit of $1/\alpha$ under $T_{\alpha,\rho}$ converges to an attracting real fixed point, whose multiplier $\nu(\alpha)$ defines a decreasing real-analytic diffeomorphism of $(0,\apd(\rho))$ onto $(-1,0)$. If $\alpha=\apd(\rho)$, it converges to the fixed point $1+e^{\xi_*}/\sqrt{|\rho|}$, of multiplier $-1$.
\item[(b)] If $\apd(\rho)<\alpha<\av(\rho)$, the orbit of $1/\alpha$ converges to an attracting real cycle of period two, whose multiplier $\nu_2(\alpha)$ defines a decreasing real-analytic diffeomorphism of $(\apd(\rho),\av(\rho))$ onto $(0,1)$.
\item[(c)] If $\alpha=\av(\rho)$, then $1/\alpha$ is a pole of $T_{\alpha,\rho}$.
\item[(d)] If $\alpha<0$, or $\av(\rho)<\alpha<1$, or $\alpha>1$, the orbit of $1/\alpha$ converges to $0$.
\end{enumerate}
Consequently, $\T_\rho\cap\R=(0,\av(\rho)]$ and $S_1(\rho)\cap\R=(0,\apd(\rho))$.
\end{theorem}

\begin{proof}[Proof of Theorem~\ref{thm:E}]
\leavevmode\par
\medskip
\noindent
\textit{Step 1. Construction of a forward-invariant
real interval.}
Let first $0<\alpha<1$, and write $T=T_\alpha$, $u=u(\alpha)$ and $F=T^2$.\gap

\emph{The case $\alpha\ge\av$.} By Lemma~\ref{lem:negreal}(e),(f), the asymptotic value $1$ is attracted to $0$, and $1/\alpha$ is either a pole of $T$ (if $\alpha=\av$) or a point of $I_L$, which is attracted to $0$. This proves (c), and (d) for $\av<\alpha<1$. Moreover, by Lemma~\ref{lem:cycles}(c), $T$ has no attracting or parabolic cycle other than $0$, so $|T'(u)|>1$ and therefore $\alpha>\apd$ by Lemma~\ref{lem:negreal}(d). Hence $\apd<\av$, and $\av<|\rho|$ by Lemma~\ref{lem:negreal}(f).\gap

\emph{The case $\alpha<\av$.} Now $y_0:=1/\alpha\in I_R$, so $T(I_R)=(y_0,\infty)\subset I_R$, and by Lemma~\ref{lem:negreal}(a) the map $F$ is increasing on $I_R$, with $SF<0$.

\medskip
\noindent
\textit{Step 2. Convergence of the even and odd
subsequences.}
Put $y_n=T^n(y_0)$. Since $y_0<u$ and $T$ is decreasing on $I_R$ with $T(u)=u$, we get $y_{2n}<u<y_{2n+1}$ for all $n$. Since $y_2\in T(I_R)$, we have $y_2>y_0$, hence $y_3=T(y_2)<T(y_0)=y_1$. As $F$ is increasing, $(y_{2n})$ increases to a limit $\bar a\in(y_0,u]$ and $(y_{2n+1})$ decreases to a limit $\bar b\in[u,y_1)$. Here $T(\bar a)=\bar b$ and $T(\bar b)=\bar a$, so $\bar a$ and $\bar b$ are fixed points of $F$; moreover $F(x)\ge y_{2n+2}>x$ for $x\in[y_{2n},y_{2n+2})$, so $F(x)>x$ on $[y_0,\bar a)$.\gap

\medskip
\noindent
\textit{Step 3. The period-doubling threshold.}
If $\alpha\le\apd$, then $F'(u)=T'(u)^2\le1$ by Lemma~\ref{lem:negreal}(d), and Lemma~\ref{lem:schwarz}(b) excludes $\bar a<u<\bar b$. Hence $\bar a=\bar b=u$: the orbit of $1/\alpha$ converges to $u$, which is attracting with multiplier $\nu(\alpha)=T'(u)\in(-1,0)$ if $\alpha<\apd$, and has multiplier $-1$ if $\alpha=\apd$; in the latter case $u=u_\rho(\xi_*)=1+e^{\xi_*}/\sqrt{|\rho|}$ by \eqref{eq:Au}. The assertion on $\nu$ in (a) is part of Lemma~\ref{lem:negreal}(d).\gap

\medskip
\noindent
\textit{Step 4. Existence and attraction of the
period-two cycle.}
If $\apd<\alpha<\av$, then $F'(u)>1$, so $u$ is repelling, and since $y_n\neq u$ for all $n$, the orbit of $1/\alpha$ does not converge to $u$. Hence $\bar a<u<\bar b$, and $\{\bar a,\bar b\}$ is a cycle of period two, of multiplier $F'(\bar a)=T'(\bar a)T'(\bar b)>0$. Since $F(x)>x$ for $x<\bar a$ close to $\bar a$, we have $F'(\bar a)\le1$, and $F'(\bar a)\neq1$ by Lemma~\ref{lem:schwarz}(c), applied to the fixed points $\bar a<u$ of $F$. Thus the cycle $\{\bar a,\bar b\}$ is attracting.\gap

\medskip
\noindent
\textit{Step 5. Monotonicity of the cycle multiplier.}
For $\apd<\alpha<\av$ write $\bar a(\alpha)<u(\alpha)<\bar b(\alpha)$ for the cycle just found and $\nu_2(\alpha)=F_\alpha'(\bar a(\alpha))\in(0,1)$, where $F_\alpha=T_\alpha^2$. As $\nu_2(\alpha)\neq1$, the fixed point $\bar a(\alpha)$ of $F_\alpha$ has a real-analytic continuation $a(\alpha')$ for $\alpha'$ near $\alpha$, which belongs to an attracting cycle of period two of $T_{\alpha'}$; by Lemma~\ref{lem:cycles}(b) this is the cycle $\{\bar a(\alpha'),\bar b(\alpha')\}$, and $a(\alpha')=\bar a(\alpha')$ because $a(\alpha')<T_{\alpha'}(a(\alpha'))$. Hence $\bar a$ and $\nu_2$ are real-analytic. Moreover $(\apd,\av)$ lies in a shell component of period two, on which the multiplier map is a holomorphic covering of $\D^*$ \cite[Theorem~4.4]{CJK23}; thus its derivative does not vanish, and $\nu_2$ is strictly monotone.\gap

Let $\alpha_j\to\apd$ in $(\apd,\av)$. Since $1/\alpha_j<\bar a(\alpha_j)<u(\alpha_j)<\bar b(\alpha_j)<T_{\alpha_j}(1/\alpha_j)$ and $1/\apd$ is not a pole of $T_{\apd}$, we may assume that $\bar a(\alpha_j)\to a^*$ and $\bar b(\alpha_j)\to b^*$, where $a^*\le u(\apd)\le b^*$ are fixed points of $F_{\apd}$ in $I_R$. As $F_{\apd}'(u(\apd))=1$, Lemma~\ref{lem:schwarz}(b) gives $a^*=b^*=u(\apd)$, and so $\nu_2(\alpha_j)\to1$.\gap

\medskip
\noindent
\textit{Step 6. Degeneration at the virtual centre.}
It remains to describe what happens to the cycle as $\alpha$ increases to $\av$. In the quadratic family, the multiplier of an attracting cycle vanishes at the centre of its hyperbolic component, where the cycle contains the critical point. Here there is no such parameter. Instead, the lower point $\bar a(\alpha)$ of the cycle approaches the pole $1/\av$ of $T_{\av}$, the upper point $\bar b(\alpha)$ escapes to $+\infty$, and the multiplier tends to $0$: the cycle degenerates to the virtual cycle $\{1/\av,\infty\}$ of Section~\ref{sec:virtual}.
Let now $\alpha_j\to\av$ in $(\apd,\av)$, and write $\bar a_j=\bar a(\alpha_j)$ and $\bar b_j=\bar b(\alpha_j)$. We claim that $\bar b_j\to+\infty$. Otherwise we may assume that $\bar b_j\to b^*\in[u(\av),\infty)$, so that $\bar a_j=T_{\alpha_j}(\bar b_j)\to a^*:=T_{\av}(b^*)\ge1/\av$. Since $T_{\alpha_j}(\bar a_j)=\bar b_j$ is bounded, $a^*$ is not the pole $1/\av$ of $T_{\av}$. Hence $T_{\av}(a^*)=b^*$ and $F_{\av}'(a^*)=\lim\nu_2(\alpha_j)\in(0,1]$ (it is not $0$ by \eqref{eq:derivative}), whereas $F_{\av}'(u(\av))>1$; so $\{a^*,b^*\}$ is an attracting or parabolic cycle of period two of $T_{\av}$, contradicting Lemma~\ref{lem:cycles}(c). This proves the claim. Now put $c_j=\rho(\alpha_j-1)>0$ and $w=e^{c_j\bar a_j}$. Then $\bar a_j\to1/\av$ and $w\to1/\av>1$, and $\bar b_j=T_{\alpha_j}(\bar a_j)$ gives $\alpha_jw-1=(w-1)/\bar b_j$, so that $|T_{\alpha_j}'(\bar a_j)|=O(\bar b_j^{\,2})$ by \eqref{eq:derivative}, while $|T_{\alpha_j}'(\bar b_j)|=O(e^{-c_j\bar b_j})$. Hence $\nu_2(\alpha_j)\to0$. Consequently $\nu_2$ is a decreasing diffeomorphism of $(\apd,\av)$ onto $(0,1)$, which proves (b); in particular $(\apd,\av)$ is an internal ray of its shell component, and $\av$ is the virtual centre of this component \cite[Theorem~D]{FK21}.\gap

\medskip
\noindent
\textit{Step 7. Classification of the remaining
real parameters.}
If $\alpha<0$, then $1/\alpha$ is attracted to $0$ by Lemma~\ref{lem:negreal}(e). If $\alpha>1$, then $T_\alpha^n(1/\alpha)=\alpha^{-1}T^n_{1/\alpha}(1)$ by Lemma~\ref{lem:basic}(c), and the orbit of $1$ under $T_{1/\alpha}$ converges to $0$ by Lemma~\ref{lem:negreal}(e). This completes the proof of (d).\gap

Finally, $\T_\rho\cap\R=(0,\av]$ by (a)--(d), and $(0,\apd)\subset S_1(\rho)$ by (a). Conversely, if $\alpha\in S_1(\rho)\cap\R$, then the orbit of $1/\alpha$ converges to an attracting fixed point other than $0$, which by (a)--(d) happens only for $0<\alpha<\apd$.
\end{proof}

\begin{table}[ht]
\centering
\small
\renewcommand{\arraystretch}{1.25}
\begin{tabular}{lll}
\toprule
\textbf{Multiplier} & \textbf{Parameter interval} & \textbf{Behaviour of the free asymptotic orbit} \\
\midrule
$0<\rho<1$  & $\alpha=\alpha_*(\rho)$ & Parabolic fixed point of multiplier $1$ \\
$0<\rho<1$  & $\alpha_*<\alpha<0$     & Attracting nonzero fixed point \\
$-1<\rho<0$ & $0<\alpha<\apd$         & Attracting nonzero fixed point \\
$-1<\rho<0$ & $\alpha=\apd$           & Indifferent fixed point of multiplier $-1$ \\
$-1<\rho<0$ & $\apd<\alpha<\av$       & Attracting cycle of period two \\
$-1<\rho<0$ & $\alpha=\av$            & Virtual cycle of period two \\
\bottomrule
\end{tabular}
\vspace{\abovecaptionskip}
\caption{Real bifurcation structure.}
\label{tab:bifurcation}
\end{table}

The preceding classification exhibits a qualitative
dependence of the real bifurcation structure on the
sign of the distinguished multiplier.
For positive multipliers, the real slice is confined
to the closure of the main shell component.
For negative multipliers, it passes through a unique
period-doubling parameter and continues along a
period-two shell component.

In particular, the real free asymptotic orbit does
not undergo a period-doubling cascade for any real attracting multiplier in this family.

\begin{remark}\label{rem:negative}
Thus for $\rho<0$ the real cusp is replaced by a period-doubling parameter, as observed for $\rho=-2/3$ in \cite[Section~6.3]{CJK23}, and the real slice continues along an internal ray of a component of period two up to its virtual centre $\av(\rho)$, at which the free asymptotic value is a pole; see Figure~\ref{fig:real}(b). There is no further bifurcation. This is in sharp contrast with the quadratic family, and also with the tangent family $it\tan z$, $t\in\R$, for which Chen~et~al.~\cite{CJK18} found cascades of cycle doubling and merging and an infinitely renormalisable map (compare the question on renormalisation in \cite[Section~7]{CJK23}). For $\rho=-2/3$ (Figure~\ref{fig:real}(b)) one finds $\apd=0.2928123\ldots$ and $\av=0.4664107\ldots$, which in the coordinate \eqref{eq:CJKcoordinate} are $\lambda=0.805052\ldots$ and $\lambda=0.381344\ldots$, the root and the virtual centre of the component of period two on the real axis in \cite[Figure~12]{CJK23}.
\end{remark}

\section{Virtual cycle parameters and the size of the Tandelbrot set}\label{sec:virtual}

A parameter $\alpha\in\C\setminus\{0,1\}$ with $T_\alpha(1/\alpha)=\infty$ is a \emph{virtual cycle parameter} of period two for the free asymptotic value \cite{CJK23,FK21}; the virtual cycle is $\{1/\alpha,\infty\}$. By \cite[Theorem~4.4]{CJK23}, the virtual centres of shell components are exactly the virtual cycle parameters. Those of period two are explicit. Let $W_k$, $k\in\Z$, be the branches of the Lambert function, numbered as in \cite{CGHJK}.

\begin{proposition}\label{prop:virtual}
Let $\rho\in\D^*$ and $\alpha\in\C\setminus\{0,1\}$. Then $1/\alpha$ is a pole of $T_{\alpha,\rho}$ if and only if $\alpha=\rho/W$ for a solution $W\neq\rho$ of $We^W=\rho e^\rho$, that is, if and only if
\[
\alpha=v_k(\rho):=\frac{\rho}{W_k(\rho e^\rho)}\qquad\text{for some }k\in\Z\setminus\{0\}.
\]
Moreover
\[
v_k(\rho)=\frac{\rho}{2\pi ik}\Bigl(1+O\Bigl(\frac{\log|k|}{|k|}\Bigr)\Bigr)\qquad\text{as }|k|\to\infty.
\]
If $\rho\in(-1,0)$, the only real $v_k(\rho)$ is $v_{-1}(\rho)=\av(\rho)$.
\end{proposition}

\begin{proof}[Proof of Proposition~\ref{prop:virtual}]
By \eqref{eq:family}, $z$ is a pole of $T_\alpha$ if and only if $\alpha e^{\rho(\alpha-1)z}=1$. For $z=1/\alpha$ and $W=\rho/\alpha$ this reads $(\rho/W)\,e^{\rho-W}=1$, that is, $We^W=\rho e^\rho$, and $\alpha\neq1$ means $W\neq\rho$. The solutions of $We^W=\rho e^\rho$ are the numbers $W_k(\rho e^\rho)$, $k\in\Z$. The range of the principal branch $W_0$ is bounded by the curve $\{-\eta\cot\eta+i\eta:\ |\eta|<\pi\}$, on which $|W|=|\eta/\sin\eta|\ge1$ \cite[Section~4]{CGHJK}; hence it contains $\D$, and $W_0(\rho e^\rho)=\rho$. The asymptotics follow from $W_k(z)=2\pi ik+O(\log|k|)$ as $|k|\to\infty$, for fixed $z\neq0$ \cite[Section~4]{CGHJK}. The last assertion is part of Lemma~\ref{lem:negreal}(f).
\end{proof}

For $\rho=1/8$, $v_{\pm1}={-0.0156804\ldots\mp0.0171136\ldots i}$, $v_{\pm2}={-0.0041702\ldots\mp0.0100609\ldots i}$. The $v_k$ are simple zeros of $\alpha\mapsto\alpha e^{\rho(\alpha-1)/\alpha}-1$: its derivative at $v_k$ is ${(1+W_k(\rho e^{\rho}))/v_k}$, and $W_k(\rho e^\rho)=-1$ would give $\rho e^\rho=-1/e$, hence $\rho=W_0(-1/e)=-1$. Compare the transversality theorem of \cite{CJK26} for virtual centres.

\begin{proposition}\label{prop:size}
The Tandelbrot set satisfies $\T\subset D(0,1/8)$.
\end{proposition}

\begin{proof}[Proof of Proposition~\ref{prop:size}]
Here $T_\alpha=T_{\alpha,1/8}$. By \cite[Lemma~4.17]{ABF}, $\T\subset\D$, and by \cite[Lemma~4.1]{ABF}, the disc $D(0,2)$ is contained in the basin of $0$ of $T_\alpha$ whenever $|\alpha|\le1$, $\alpha\neq1$; so such a parameter is not in $\T$ if $|T_\alpha(1/\alpha)|<2$. Let $1/8\le|\alpha|\le1$, $\alpha\neq1$, and put $\beta=1/\alpha$, $s=(1-\beta)/8$ and $E=(e^s-1)/s$. Since $e^s-\beta=(e^s-1)+8s$,
\[
T_\alpha(1/\alpha)=\frac{e^s-1}{\alpha e^s-1}=\frac{\beta\,(e^s-1)}{e^s-\beta}=\frac{\beta E}{E+8}.
\]
Let
\[
\varphi(t)=\frac{e^t-1}{t}=\sum_{k\ge0}\frac{t^k}{(k+1)!}.
\]
As $|s|\le(1+|\beta|)/8\le9/8$, we get
\[
|E-1|\le\varphi(9/8)-1<0.85,
\]
hence $|E|<1.85$ and $|E+8|>8.15$. Therefore
\[
|T_\alpha(1/\alpha)|<\frac{8\cdot1.85}{8.15}<2.\qedhere
\]
\end{proof}

The enclosure in Proposition~\ref{prop:size}
is unlikely to be optimal.
Numerical computations on a grid (Figure~\ref{fig:main}) suggest that
$\mathcal T\subset D(0,0.025)$ and that the
leftmost point of $\mathcal T$ has real part
approximately $-0.0229$.
These observations indicate that a substantially
smaller enclosing disc may be attainable.

\section{Further questions}

The explicit uniformisation developed in this paper
provides a detailed description of the main shell
component and its boundary.
It also suggests several questions concerning
higher-period components and the global geometry
of the parameter space.

\medskip
\noindent
\textbf{Higher-period shell components.}
The Jordan curve property of the main shell
component follows from a rigidity theorem for
non-repelling fixed points.
It is natural to ask whether a corresponding
rigidity principle can be developed for periodic
cycles of higher period.

\begin{question}
For which shell components of period $p\geq2$
is the boundary a Jordan curve?
Can their boundary parametrisations be described
explicitly in terms of the cycle multiplier?
\end{question}

\medskip
\noindent
\textbf{Geometry near the virtual centre.}
The asymptotic formula for the parabolic parameters
shows that the cusps accumulate at the virtual
centre at a rate of order $1/|n|$.
A finer analysis of this accumulation may provide
additional information about the local geometry
of the boundary.

\begin{question}
What is the asymptotic form of the boundary
$\partial S_1(\rho)$ near its virtual centre?
In particular, can the local geometry between
successive cusps be described by a suitable
rescaling?
\end{question}

\medskip
\noindent
\textbf{The optimal enclosing disc.}
The inclusion $\mathcal T\subset D(0,1/8)$
improves the previously available estimate.
The numerical evidence presented in
Figure~\ref{fig:main} suggests that the
optimal radius is considerably smaller.

\begin{question}
Determine the constant
\[
R_{\mathcal T}
=\max_{\alpha\in\mathcal T}|\alpha|
\]
and characterise the parameters at which this
maximum is attained.
\end{question}

These questions indicate several directions in
which the relation between singular orbits,
multiplier coordinates and parameter-space
geometry may be investigated further.

\section*{Declarations}

\noindent\textbf{Funding.} No funding was received for this work.

\noindent\textbf{Data Availability Statement.} No datasets were generated or analysed during the current study. All numerical values were computed from the closed formulas and checked by direct iteration; a Python script that reproduces them, and both figures, is available from the authors on reasonable request.

\noindent\textbf{Conflict of Interest.} The authors declare that there is no conflict of interest.

\end{document}